\documentclass[11pt,a4paper]{article}

\usepackage[margin=2.2cm]{geometry}
\usepackage[T1]{fontenc}
\usepackage[utf8]{inputenc}
\usepackage{lmodern}
\usepackage{microtype}
\usepackage{amsmath,amssymb,amsthm,mathrsfs}
\usepackage{mathtools}
\usepackage{array,booktabs,graphicx}
\usepackage{xcolor}
\usepackage{tikz}
\usetikzlibrary{arrows.meta,positioning,calc}
\usepackage{tikz-cd}
\tikzcdset{row sep=1.2em}
\usepackage{fancyhdr}
\usepackage{hyperref}

\definecolor{manuscriptblue}{HTML}{164272}
\definecolor{citationred}{HTML}{91342A}
\definecolor{headergray}{HTML}{5A626C}
\hypersetup{
  colorlinks=true,
  linkcolor=manuscriptblue,
  citecolor=citationred,
  urlcolor=manuscriptblue,
  pdftitle={Positivity of Schubert Structure Constants in $QK_T(G/B)$},
  pdfauthor={Likai Yang}
}

\newtheorem{theorem}{Theorem}[section]
\newtheorem{proposition}[theorem]{Proposition}
\newtheorem{lemma}[theorem]{Lemma}
\theoremstyle{definition}
\newtheorem{remark}[theorem]{Remark}

\title{Positivity of Schubert Structure Constants in $QK_T(G/B)$}
\author{Likai Yang}
\date{}

\begin{document}
\maketitle

\begin{abstract}
Let $X = G/B$ be a complex complete flag variety and $T \subset B$ a maximal torus in a Borel subgroup. We prove Kumar's positivity conjecture for the Schubert structure constants of the product on $QK_T(X)$. To prove this, we express each coefficient(up to sign) $(-1)^{|J|}[x^J]N_{uv}^{w,d}$ of these structure constants as the Euler characteristic of a boundary ideal sheaf $\mathcal{O}_Y(-\Delta)$ on a smooth proper Deligne--Mumford stack $Y$, and show the cohomology groups vanish outside the top degree.

\end{abstract}

\tableofcontents

\section{Introduction and Overview of the Proof}

\subsection{Main Result and Context}

In the classical $K$-theory of a complex flag variety $X = G/B$, the structure constants in the Schubert basis exhibit alternating signs \cite{Brion02}. In equivariant $K$-theory $K_T(X)$, the structure constants are virtual characters of the maximal torus $T$, and the positivity theorem of Anderson--Griffeth--Miller \cite[Theorem 4.2 and Corollary 5.3]{AGM11} states that their expansions in the simple-root variables have nonnegative integer coefficients after multiplying by the classical sign.

Givental and Lee introducedthe product on $QK_T(X)$(see \cite[\S~2]{LLMS18}). The cohomological Gromov–Witten product uses the Poincaré pairing, and its \(K\)-theoretic analogue uses the Euler pairing deformed by two-point invariants of positive curve degree. Even in simple coroot degree, inverting this pairing subtracts a two-point contribution from a three-point invariant \cite[\S~6, (8)]{LM14}.
We prove the positivity conjecture for complete flags in the formulation
of Kumar \cite[Conjecture~7.6]{Kum26}. For the type~$A$ formulation of
the conjecture of Buch, Chaput, Mihalcea, and Perrin, see
\cite[\S~2.1, (6)]{FGLX26}.

Let $G$ be a connected, simply connected simple complex algebraic group, $T \subset G$ a maximal torus, and $B, B^- \subset G$ opposite Borel subgroups containing $T$. Write $X = G/B$ and $W = N_G(T)/T$, with length function $\ell$. Our conventions for Schubert varieties and their equivariant $K$-theory classes are
{\thickmuskip=2.5mu
$$
X^u = \overline{B^- u B/B} \;(\operatorname{codim}_X X^u = \ell(u)), \quad
X_w = \overline{B w B/B} \;(\dim X_w = \ell(w)), \quad
E_u = [\mathcal{O}_{X^u}] \in K_T(X). 
$$
}
Let $\alpha_1,\ldots,\alpha_r$ be the simple roots of $B$ and $s_1,\ldots,s_r$ the corresponding simple reflections. We identify the curve class $[X_{s_i}] \in H_2(X,\mathbb{Z})$ with the simple coroot $\alpha_i^\vee$, and write $q^d = \prod_{i=1}^r q_i^{d_i}$ for an effective degree $d = \sum_{i=1}^r d_i \alpha_i^\vee$ ($d_i \ge 0$). Denote by $R(T)$ the character ring of $T$. Write $\star$ for the product on $QK_T(X)$. Its Schubert structure constants
$N_{uv}^{w,d}\in R(T)$ are defined by
\begin{equation}\label{eq:qprod}
E_u \star E_v = \sum_{d \ge 0} \sum_{w \in W} q^d N_{uv}^{w,d} E_w.
\end{equation}

\begin{theorem}[Kumar's Positivity Conjecture \cite{Kum26}]\label{thm:main}
Set $x_i = e^{-\alpha_i} - 1$ for $1 \le i \le r$. For all $u,v,w \in W$ and all effective degrees $d$,
$$
(-1)^{\ell(u)+\ell(v)-\ell(w)} N_{uv}^{w,d} \in \mathbb{Z}_{\ge 0}[x_1,\ldots,x_r].
$$

\end{theorem}

\begin{remark}[Conventions and prior cases]
Let $w_0 \in W$ be the longest element. Kumar \cite[Conjecture 7.6]{Kum26} indexes the class $[\mathcal{O}_{X_{xw_0}}]$ by $x$. Left translation by a representative of $w_0$ sends $X^u$ to $X_{w_0 u}$, acts on $R(T)$ by $w_0$, and fixes curve classes because $G$ is connected. Thus the dictionary between conventions is
$$
u \longmapsto x = w_0 u w_0, \qquad e^{-\alpha_i} - 1 \longmapsto e^{\alpha_{i^*}} - 1, \qquad w_0 \alpha_i = -\alpha_{i^*}.
$$
By \cite[Proposition 7.7]{Kum26}, Theorem~\ref{thm:main} also implies Conjecture~4.10 there for the modified convolution product. For $X=G/B$, the degree contributes no additional sign, since
$\int_d c_1(TX)=2\sum_i d_i$ by Lemma~\ref{lem:pol}.

Lenart, Naito, and Sagaki established the equivariant Chevalley formula
for multiplication by a Schubert divisor \cite[Theorem~12]{LNS21}.
For complete flags in type~$A_{n-1}$, Fan, Guo, Li, and Xiong proved the positivity asserted in Theorem~\ref{thm:main} when one factor is indexed by $s_i s_{i+1}\cdots s_k$ with $1\leq i\leq k<n$ \cite[Theorem~5.3]{FGLX26}. For each simple coroot degree, Li and Mihalcea gave an equivariant formula and proved non-equivariant sign alternation \cite[Theorem 6.1]{LM14}; their Remark~6.7 points to the role of big and nef boundary divisors in equivariant positivity. In Section~4 we construct such a divisor on each positive-dimensional component of our incidence stack.

\end{remark}

\textbf{AI Disclosure} I developed the mathematical arguments through the reduction of coefficient extraction to an Euler characteristic on the base $S$ by myself without AI assistance. For the second part of the proof, I gave GPT Astra 6.2 the idea discussed by Li and Mihalcea in \cite[Remark~6.7]{LM14}. I asked it to realize the coefficient as an Euler characteristic on an incidence stack $Y$ and to construct a big and nef divisor supported on the boundary of each positive-dimensional component of $Y$. The model proposed the specific geometric construction used in the paper. I independently checked the construction and its proof in full.

I wrote the abstract and introduction myself. And I used Gemini Neon to draft the manuscript following the introduction and my draft. And prepare the figures and tables. I reviewed and revised the proofs throughout the manuscript and take responsibility for the final text and its mathematical content.

\subsection{Architecture of the Proof and Key Notation}

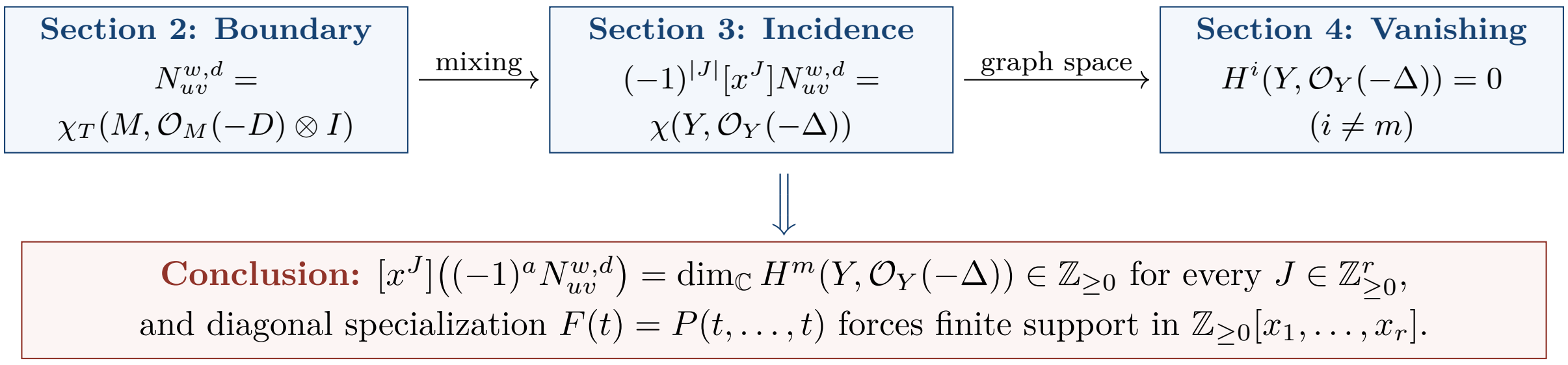
\begin{figure}[!htbp]
\centering
\definecolor{ProofBlue}{RGB}{22,66,114}
\definecolor{ProofBlueFill}{RGB}{243,247,252}
\definecolor{ProofRed}{RGB}{145,52,42}
\definecolor{ProofRedFill}{RGB}{252,245,244}
\begin{tikzpicture}[x=\linewidth,y=1cm]
  \node[draw=ProofBlue,fill=ProofBlueFill,align=center,inner sep=3pt,
        minimum width=.247\linewidth,minimum height=14.7mm,font=\footnotesize]
    (boundary) at (.146,0)
    {\textcolor{ProofBlue}{\textbf{Section 2: Boundary}}\\ [2pt]
     $N_{uv}^{w,d}=$\\ [1pt]
     $\chi_T(M,\mathcal{O}_M(-D)\otimes I)$};
  \node[draw=ProofBlue,fill=ProofBlueFill,align=center,inner sep=3pt,
        minimum width=.247\linewidth,minimum height=14.7mm,font=\footnotesize]
    (incidence) at (.480,0)
    {\textcolor{ProofBlue}{\textbf{Section 3: Incidence}}\\ [2pt]
     $(-1)^{|J|}[x^J]N_{uv}^{w,d}=$\\ [1pt]
     $\chi(Y,\mathcal{O}_Y(-\Delta))$};
  \node[draw=ProofBlue,fill=ProofBlueFill,align=center,inner sep=3pt,
        minimum width=.247\linewidth,minimum height=14.7mm,font=\footnotesize]
    (vanishing) at (.854,0)
    {\textcolor{ProofBlue}{\textbf{Section 4: Vanishing}}\\ [2pt]
     $H^i(Y,\mathcal{O}_Y(-\Delta))=0$\\ [1pt]
     $(i\ne m)$};
  \draw[->,shorten >=3pt,shorten <=3pt] (boundary.east)
    -- node[above,font=\scriptsize,inner sep=1pt] {mixing} (incidence.west);
  \draw[->,shorten >=3pt,shorten <=3pt] (incidence.east)
    -- node[above,font=\scriptsize,inner sep=1pt] {graph space} (vanishing.west);
  \node[text=ProofBlue] at (.5,-1.27) {$\Big\Downarrow$};
  \node[draw=ProofRed,fill=ProofRedFill,align=center,inner sep=4pt,
        minimum width=.934\linewidth,font=\small] at (.5,-2.24)
    {\textcolor{ProofRed}{\textbf{Conclusion:}}
     $[x^J]\bigl((-1)^aN_{uv}^{w,d}\bigr)
      =\dim_{\mathbb{C}}H^m(Y,\mathcal{O}_Y(-\Delta))\in\mathbb{Z}_{\ge 0}$
     for every $J\in\mathbb{Z}_{\ge 0}^{r}$,\\ [1pt]
     and diagonal specialization $F(t)=P(t,\ldots,t)$ forces finite support in
     $\mathbb{Z}_{\ge 0}[x_1,\ldots,x_r]$.};
\end{tikzpicture}
\caption{Global logical flow of the proof of Theorem~\ref{thm:main}, where
$I=\operatorname{ev}_1^* E_u\otimes\operatorname{ev}_2^* E_v\otimes\operatorname{ev}_3^*\xi_w$,
$a=\ell(u)+\ell(v)-\ell(w)$, $m=|J|+\int_d c_1(TX)-a$, and $P=(-1)^aN_{uv}^{w,d}$.}
\label{fig:overview}
\end{figure}

The proof proceeds in three main steps, summarized in Figure~\ref{fig:overview}; Table~\ref{tab:notation} collects the main spaces and morphisms used throughout the paper.

\begin{table}[!htbp]
\centering
\small
\begin{tabular}{@{}p{\dimexpr.44\linewidth-2\tabcolsep\relax}p{.56\linewidth}@{}}
\toprule
\textbf{Symbol} & \textbf{Geometric meaning} \\
\midrule
$M_{k,e}=\overline{\mathcal{M}}_{0,k}(X,e)$, \ $M=M_{3,d}$ &
Moduli stack of genus-$0$, $k$-pointed degree-$e$ stable maps to $X$, with evaluations $\operatorname{ev}_i:M_{k,e}\to X$ \\
$D=\bigcup_{0<\eta\le d}D_\eta\subset M$ &
Reduced simple normal crossings (SNC) divisor separating markings $1,2$ from marking $3$ \\
$C_{\mathbf{d}}=M_{3,d_0}\times_X M_{2,d_1}\times_X\cdots\times_X M_{2,d_k}$ &
Chain stack for an ordered decomposition $\mathbf{d}=(d_0,\ldots,d_k)$, with gluing map $\kappa_{\mathbf{d}}:C_{\mathbf{d}}\to M$ \\
$T_{\mathrm{ad}}=T/Z(G)$, \ $E_J\to S=\prod_i\mathbb{P}^{j_i}$ &
Adjoint torus and mixing principal $T_{\mathrm{ad}}$-bundle; $B_J=\bigcup_{j_i>0}H_i\subset S$ hyperplane boundary \\
$\overline{V}=E_J\times^{T_{\mathrm{ad}}}V$ &
Associated bundle over $S$ for any $T_{\mathrm{ad}}$-space $V$ \\
$Z=\overline{Z}^{u}\times_S\overline{Z}^{v}\times_S\overline{Z}_w$, \ $\mathcal{W}=\overline{X}\times_S\overline{X}\times_S\overline{X}$ &
Fiber product of mixed Bott--Samelson resolutions and target of triple evaluation \\
$Y=\overline{M}\times_{\mathcal{W}}Z$, $\Delta=(D_Y\cup\partial Z_{w,Y}\cup B_{J,Y})_{\mathrm{red}}$ &
Smooth proper incidence stack for general $\gamma=(\gamma_1,\gamma_2)\in\Gamma$ and its SNC boundary \\
$\Phi:M\to\mathbb{P}(V_{\mathrm{pol}})$, \ $\Phi_Y:Y\to\mathbb{P}_S(\mathcal{V}_J)$ &
Graph-space contraction from $\iota_{2\rho}:X\hookrightarrow\mathbb{P}(V_{2\rho})$ and its mixed pullback \\
$\tau:\mathcal{R}\to\mathcal{Y}$ &
Root stack obtained by taking simultaneous $n$-th roots of the irreducible components of $\Delta$ \\
\bottomrule
\end{tabular}
\caption{Summary of principal spaces and morphisms used throughout the paper.}
\label{tab:notation}
\end{table}

\section{The Equivariant Boundary Formula}\label{sec:boundary}

We use the expansion over chains of stable maps studied by Buch and
Mihalcea, in the equivariant form recalled in \cite[\S~2]{LLMS18}.
Inverting the deformed Euler pairing gives an alternating sum over chains of stable maps. These chains correspond to intersections of separating boundary divisors, and their alternating sum gives the class of $\mathcal{O}_M(-D)$. 

Write $M_{k,e}=\overline{\mathcal{M}}_{0,k}(X,e)$ and $M=M_{3,d}$. The $i$-th evaluation morphism $\operatorname{ev}_i:M_{k,e}\to X$ sends $(C,p_1,\ldots,p_k,h)$ to $h(p_i)$. The equivariant Euler pairing is
$$
g(a,b)=\chi_T(X,a\otimes^{\mathbf{L}} b),\qquad a,b\in K_T(X).
$$
Let $\partial X_w=X_w\setminus BwB/B$ with its reduced structure, and extend its ideal sheaf on $X_w$ by zero to $X$ \cite[\S~2.8, Lemma~2.2]{AGM11}. The dual Schubert class is
$$
\xi_w=[\mathcal{O}_{X_w}(-\partial X_w)]\in K_T(X),\qquad
g(E_z,\xi_w)=\delta_{zw}.
$$
All $K$-theoretic pullbacks, pushforwards, and tensor products below are derived. Let $D\subset M$ be the reduced union of boundary divisors separating markings $1,2$ from marking $3$ (with $D=\emptyset$ when $d=0$), and equip $\mathcal{O}_M(-D)$ with its induced $T$-linearization.

\begin{proposition}[Equivariant boundary formula]\label{prop:boundary}
The divisor $D$ has simple normal crossings on $M$. For every effective degree $d$ and all $u,v,w\in W$,
\begin{equation}\label{eq:boundary}
N_{uv}^{w,d}=\chi_T\bigl(M,\mathcal{O}_M(-D)\otimes\operatorname{ev}_1^*E_u
\otimes\operatorname{ev}_2^*E_v\otimes\operatorname{ev}_3^*\xi_w\bigr).
\end{equation}
\end{proposition}

\subsection{Smoothness of Stable Maps and the Inversion Formula}

Since $TX$ is globally generated, $X=G/B$ is convex. For any genus-zero stable map $h:C\to X$ and smooth marking $p\in C$. We have $h^*TX$ is a quotient of $\mathcal{O}_C^{\oplus N}$ for some $N$, and we set $V=h^*TX$.. We have $H^1(C,\mathcal{O}_C)=0 $ by arithmetic genus zero, and the restriction
of constants to $p$ gives $H^1(C,\mathcal{O}_C(-p))=0$.
As coherent sheaves on $C$ have no cohomology in degree two, the
surjection and its twist by $-p$ give
\begin{equation}\label{eq:obstruction}
H^1(C,V)=H^1(C,V(-p))=0.
\end{equation}
Let $\pi$ and $f$ denote the universal curve and universal map over
$M_{k,e}$. For the morphism $\mathrm{ft}$ forgetting the map and
retaining the pointed prestable curve, the relative obstruction theory is
$(R\pi_*f^*TX)^\vee\to L_{\mathrm{ft}}$
\cite[after Proposition~4 and in the proof of Theorem~6]{Beh97}.
The first vanishing in \eqref{eq:obstruction} gives smoothness of
$\mathrm{ft}$. Since the stack of pointed prestable curves is smooth,
so is $M_{k,e}$. With the pointed source fixed, the differential of evaluation at $p$ is the restriction map
$$H^0(C,V)\longrightarrow V_p,$$
which is surjective by the second vanishing in (3). Hence each evaluation morphism is smooth.
$$
\mathfrak{M}_{0,k}\xleftarrow{\mathrm{ft}\ (\text{smooth})}M_{k,e}
\xrightarrow{\operatorname{ev}_i\ (\text{smooth})}X.
$$
If $M_\tau\subset M$ denotes the stratum with dual tree $\tau$, its local defining equations on an \'etale chart are the independent node-smoothing parameters $t_a$ for edges $a\in E(\tau)$. In particular,
$$
\dim M=\chi(C,V)=\dim X+\int_d c_1(TX),\qquad
\dim M_\tau=\dim M-|E(\tau)|.
$$
The restriction $\operatorname{ev}_i|_{M_\tau}:M_\tau\to X$ remains smooth because the differential along the $G$-orbit surjects onto $T_{h(p_i)}X$. By \eqref{eq:obstruction} and cohomology and base change,
$R^1\pi_*f^*TX=0$. Thus the relative obstruction theory is
concentrated in degree zero and identifies with the relative cotangent
bundle. The intrinsic normal cone is the entire bundle stack
$[0/T_{\mathrm{ft}}]$. Pulling its structure sheaf back along the zero
section gives $\mathcal{O}_{M_{k,e}}^{\mathrm{vir}}=\mathcal{O}_{M_{k,e}}$
in $K_T(M_{k,e})$, since the construction is $T$-equivariant
(cf.\ \cite[Definition~2.2 and Remark~2.3]{Qu18}).

For $k=3$, $e\geq0$ and for $k=2$, $e>0$, define the $K$-theoretic Gromov--Witten invariants
$$
\langle a_1,\ldots,a_k\rangle_e=\chi_T\biggl(M_{k,e},\bigotimes_{i=1}^k\operatorname{ev}_i^*a_i\biggr).
$$
For $e>0$, inserting the unit in the third slot gives the two-point
invariant, since the morphism forgetting the third marking is the
universal genus-zero curve and the derived pushforward of its
structure sheaf is $\mathcal{O}_{M_{2,e}}$. The following identities
define the deformed Euler pairing $G_q$ and characterize the product
$\star$ (cf.\ \cite[\S~4.1]{BCX24} at $t=0$).
$$
G_q(a,b)=g(a,b)+\sum_{e>0}q^e\langle a,b\rangle_e,\qquad
G_q(a\star b,c)=\sum_{e\geq0}q^e\langle a,b,c\rangle_e.
$$
Using the evaluation correspondences
$$
X\xleftarrow{\operatorname{ev}_1}M_{2,e}\xrightarrow{\operatorname{ev}_2}X,
\qquad
X\times X\xleftarrow{(\operatorname{ev}_1,\operatorname{ev}_2)}M_{3,e}\xrightarrow{\operatorname{ev}_3}X,
$$
define the $R(T)$-linear operators $T_e$ ($e>0$) and bilinear maps $F_e$ ($e\geq0$) by
$$
T_eh=(\operatorname{ev}_2)_*\operatorname{ev}_1^*h\quad(e>0),\qquad
F_e(a,b)=(\operatorname{ev}_3)_*(\operatorname{ev}_1^*a\otimes\operatorname{ev}_2^*b)\quad(e\geq0).
$$
For $e=0$, $M_{3,0}=X$ gives $F_0(a,b)=ab$. By the projection formula, for every $c\in K_T(X)$,
$$
\begin{aligned}
g(T_eh,c)
&=\chi_T\bigl(X,(\operatorname{ev}_2)_*(\operatorname{ev}_1^*h)\otimes c\bigr)
=\chi_T\bigl(M_{2,e},\operatorname{ev}_1^*h\otimes\operatorname{ev}_2^*c\bigr)=\langle h,c\rangle_e,\\
g(F_e(a,b),c)
&=\chi_T\bigl(X,(\operatorname{ev}_3)_*(\operatorname{ev}_1^*a\otimes\operatorname{ev}_2^*b)\otimes c\bigr)
=\chi_T\bigl(M_{3,e},\operatorname{ev}_1^*a\otimes\operatorname{ev}_2^*b\otimes\operatorname{ev}_3^*c\bigr)=\langle a,b,c\rangle_e.
\end{aligned}
$$
Summing over $e$, put $T(q)=\sum_{e>0}q^e T_e$ and $F(a,b;q)=\sum_{e\geq0}q^eF_e(a,b)$. Then
$$
g\bigl((1+T(q))(a\star b),c\bigr)=G_q(a\star b,c)=g\bigl(F(a,b;q),c\bigr).
$$
Non-degeneracy of $g$ (Schubert duality) yields $(1+T(q))(a\star b)=F(a,b;q)$. Expanding $(1+T(q))^{-1}=\sum_{k\geq0}(-1)^k T(q)^k$ in positive curve degree gives
\begin{equation}\label{eq:inv}
[q^d](a\star b)=\sum_{k\geq0}(-1)^k
\sum_{\substack{d_0+\cdots+d_k=d\\d_0\geq0,\ d_1,\ldots,d_k>0}}
T_{d_k}\cdots T_{d_1}F_{d_0}(a,b).
\end{equation}
For $d=\sum_i d'_i\alpha_i^\vee$, only terms with $k\leq\sum_i d'_i$ contribute.

\subsection{Chains, Tor-Independent Base Change, and Gluing Loci}

For each ordered degree decomposition $\mathbf{d}=(d_0,d_1,\ldots,d_k)$ appearing in \eqref{eq:inv}, form the iterated fiber product (the chain stack)
$$
C_{\mathbf{d}}=M_{3,d_0}\times_X M_{2,d_1}\times_X\cdots\times_X M_{2,d_k}\xrightarrow{\ \kappa_{\mathbf{d}}\ } M .
$$
The gluing morphism $\kappa_{\mathbf{d}}$ attaches each outgoing marking (marking $3$ of $M_{3,d_0}$ and marking $2$ of each $M_{2,d_j}$) to the next incoming marking (marking $1$ of $M_{2,d_j}$). The first factor carries both inputs $1,2$, and the final outgoing marking becomes marking $3$. For $k=0$, $\kappa_{(d)}=\mathrm{id}_M$.

\paragraph{Single-node gluing via Tor-independent base change.}
Consider one gluing step: let $A$ be the chain already formed and $B=M_{2,e}$ the next factor, with outgoing evaluation $s:A\to X$ and incoming evaluation $t:B\to X$. The fiber product $A\times_X B$ sits in the Cartesian square
\begin{equation}\label{eq:glue-sq}
\begin{tikzcd}[column sep=3.4em,row sep=2.4em]
A\times_X B \arrow[r,"i"] \arrow[d,"e_{\mathrm{node}}"'] \arrow[dr,phantom,"\lrcorner" description]
  & A\times B \arrow[d,"s\times t"] \\
X \arrow[r,"\delta"'] & X\times X
\end{tikzcd}
\end{equation}
where $\delta:X\hookrightarrow X\times X$ is the diagonal and $e_{\mathrm{node}}$ is the common evaluation at the two attaching markings.

\begin{lemma}[Gluing identity]\label{lem:gluing}
The Cartesian square \eqref{eq:glue-sq} is Tor-independent. Consequently, in $K_T(A\times B)$,
$$
i_*[\mathcal{O}_{A\times_X B}]=(s\times t)^*[\mathcal{O}_{\mathrm{diag}\,X}]
=\sum_{z\in W}s^*\xi_z\boxtimes t^*E_z .
$$
\end{lemma}

\begin{proof}
Factor \eqref{eq:glue-sq} into two stacked Cartesian squares:
$$
\begin{tikzcd}[column sep=4.2em,row sep=2em]
 A\times_X B\arrow[r,"i"]\arrow[d,"\operatorname{pr}_A"']\arrow[dr,phantom,"\lrcorner" description]
 & A\times B\arrow[d,"\mathrm{id}_A\times t\ (\text{smooth})"]\\
 A\arrow[r,"{(\mathrm{id}_A,s)}"]\arrow[d,"s"']\arrow[dr,phantom,"\lrcorner" description]
 & A\times X\arrow[d,"s\times\mathrm{id}_X"]\\
 X\arrow[r,"\delta"'] & X\times X
\end{tikzcd}
$$
In the bottom square, the pullback of $\delta$ along $s\times\mathrm{id}_X$ is the graph morphism $(\mathrm{id}_A,s):A\hookrightarrow A\times X$. Choosing local regular coordinates $x_1,\ldots,x_n$ on the smooth variety $X$, the diagonal $\delta$ is cut out locally by the regular sequence $x_j\otimes1-1\otimes x_j$ ($1\leq j\leq n$). Pulling back to $A\times X$ yields $s^*(x_j)\otimes1-1\otimes x_j$. Since $\operatorname{pr}_A:A\times X\to A$ is smooth with fiber coordinates $x_1,\ldots,x_n$, these shifted fiber coordinates form a regular sequence in $\mathcal{O}_{A\times X}$ (cutting out the section $(\mathrm{id}_A,s)$ of $\operatorname{pr}_A$). Hence the pulled-back Koszul complex is exact in positive homological degrees with degree-zero homology $\mathcal{O}_A$ (the structure sheaf of the graph), so the bottom square is Tor-independent.

In the top square, $t:B=M_{2,e}\to X$ is smooth, so $\mathrm{id}_A\times t$ is flat, thus the top square is a flat base change and automatically Tor-independent. Composing the two squares proves that \eqref{eq:glue-sq} is Tor-independent.

By Tor-independent base change, $L(s\times t)^*\delta_*\mathcal{O}_X\simeq i_*Le_{\mathrm{node}}^*\mathcal{O}_X=i_*\mathcal{O}_{A\times_X B}$. Apply Schubert duality \cite[\S~2.8, Lemma~2.2]{AGM11} to $X\times X$
with the diagonal $T$-action. The classes $\xi_z\boxtimes E_y$ and
$E_z\boxtimes\xi_y$ form dual bases. By the projection formula, the
pairing of $[\mathcal{O}_{\mathrm{diag}\,X}]$ with $E_z\boxtimes\xi_y$
is $g(E_z,\xi_y)=\delta_{zy}$. Thus
$[\mathcal{O}_{\mathrm{diag}\,X}]=\sum_{z\in W}\xi_z\boxtimes E_z$.
Pulling back along $s\times t$ gives
$$
i_*[\mathcal{O}_{A\times_X B}]=(s\times t)^*[\mathcal{O}_{\mathrm{diag}\,X}]
=\sum_{z\in W}s^*\xi_z\boxtimes t^*E_z .
\eqno\hbox{\qedhere}
$$
\end{proof}

Write $I=\operatorname{ev}_1^*a\otimes\operatorname{ev}_2^*b\otimes\operatorname{ev}_3^*\xi_w$ on $M$. For $k=1$, take $A=M_{3,d_0}$, $B=M_{2,d_1}$, and set $L=(\operatorname{ev}_1^*a\otimes\operatorname{ev}_2^*b)\boxtimes\operatorname{ev}_2^*\xi_w$ on $A\times B$ (where marking $2$ of $B$ is outgoing). Then $\kappa_{(d_0,d_1)}^*I=i^*L$. By the projection formula $i_*i^*L=L\otimes i_*[\mathcal{O}_{A\times_X B}]$, Lemma~\ref{lem:gluing}, and the exterior product formula for $\chi_T$,
$$
\begin{aligned}
\chi_T\bigl(C_{(d_0,d_1)},\kappa_{(d_0,d_1)}^*I\bigr)
&=\chi_T\bigl(A\times B,L\otimes i_*[\mathcal{O}_{A\times_X B}]\bigr)\\
&=\sum_{z\in W}\chi_T\bigl(A,\operatorname{ev}_1^*a\otimes\operatorname{ev}_2^*b\otimes s^*\xi_z\bigr)\cdot
\chi_T\bigl(B,t^*E_z\otimes\operatorname{ev}_2^*\xi_w\bigr)\\
&=\sum_{z\in W}\langle a,b,\xi_z\rangle_{d_0}\langle E_z,\xi_w\rangle_{d_1}\\
&=\sum_{z\in W} g\bigl(F_{d_0}(a,b),\xi_z\bigr)g\bigl(T_{d_1}E_z,\xi_w\bigr)
=g\bigl(T_{d_1}F_{d_0}(a,b),\xi_w\bigr).
\end{aligned}
$$
Iterating at each successive node gives, for every $\mathbf{d}=(d_0,\ldots,d_k)$,
\begin{equation}\label{eq:chain-eval}
g\bigl(T_{d_k}\cdots T_{d_1}F_{d_0}(a,b),\xi_w\bigr)=\chi_T\bigl(C_{\mathbf{d}},\kappa_{\mathbf{d}}^*I\bigr).
\end{equation}
Pairing \eqref{eq:inv} with $\xi_w$ and setting $(a,b)=(E_u,E_v)$ extracts the coefficient of $E_w$ and recovers the equivariant chain formula of \cite{LLMS18}:
\begin{equation}\label{eq:chain-sum}
N_{uv}^{w,d}=\sum_{\mathbf{d}=(d_0,\ldots,d_k)}(-1)^k\chi_T\bigl(C_{\mathbf{d}},\kappa_{\mathbf{d}}^*I\bigr)
\qquad(a=E_u,\ b=E_v).
\end{equation}
To interpret (7) as inclusion–exclusion for $D$, we must recover the gluing nodes from the resulting stable map. 
\begin{figure}[htbp]
\centering
\begin{tikzpicture}[x=1.05cm,y=0.8cm,>=stealth]
  \draw[thin] (-1.1,1)--(-0.15,1)--(1.3,0)--(-0.15,-1)--(-1.1,-1);
  \node[left] at (-1.1,1) {$p_1$};
  \node[left] at (-1.1,-1) {$p_2$};
  \fill (-0.15,1) circle (2pt);
  \fill (-0.15,-1) circle (2pt);
  \draw[red!65!black] (1.3,0)--(3.25,0);
  \draw[densely dotted] (3.9,0)--(5.0,0);
  \draw[red!65!black] (5.55,0)--(7.65,0);
  \draw[thin] (7.65,0)--(8.75,0) node[right] {$p_3$};
  \draw[thin] (3.25,0)--(3.25,-0.73);
  \draw[thin] (5.55,0)--(5.55,-0.73);
  \fill[red!65!black] (1.3,0) circle (3pt);
  \fill (3.25,0) circle (2pt);
  \fill (5.55,0) circle (2pt);
  \fill (7.65,0) circle (2pt);
  \draw[fill=white] (3.25,-0.83) circle (2pt);
  \draw[fill=white] (5.55,-0.83) circle (2pt);
  \node[above,text=red!65!black,font=\scriptsize] at (1.3,.35) {median $v$};
  \node[above,text=red!65!black,font=\scriptsize] at (2.3,.16) {$x_s$};
  \node[above,text=red!65!black,font=\scriptsize] at (6.6,.16) {$x_1$};
  \draw[->,blue!65!black] (2.3,-2.05)--(8.7,-2.05);
  \node[above,text=blue!65!black,font=\scriptsize] at (4.28,-2.05) {tail $C_{x_s}^{+}$, deg $\eta_s\leq d$};
  \draw[->,blue!65!black] (6.6,-1.30)--(8.7,-1.30);
  \node[below,text=blue!65!black,font=\scriptsize] at (7.65,-1.30) {tail $C_{x_1}^{+}$, deg $\eta_1$};
\end{tikzpicture}
\caption{Dual tree of a 3-pointed stable map with separating nodes $x_1,\ldots,x_s$ (hollow circles denote lateral branches). Along the path from $p_3$ to the median $v$, the tail degrees satisfy $0<\eta_1<\cdots<\eta_s\leq d$.}\label{fig:separating}
\end{figure}
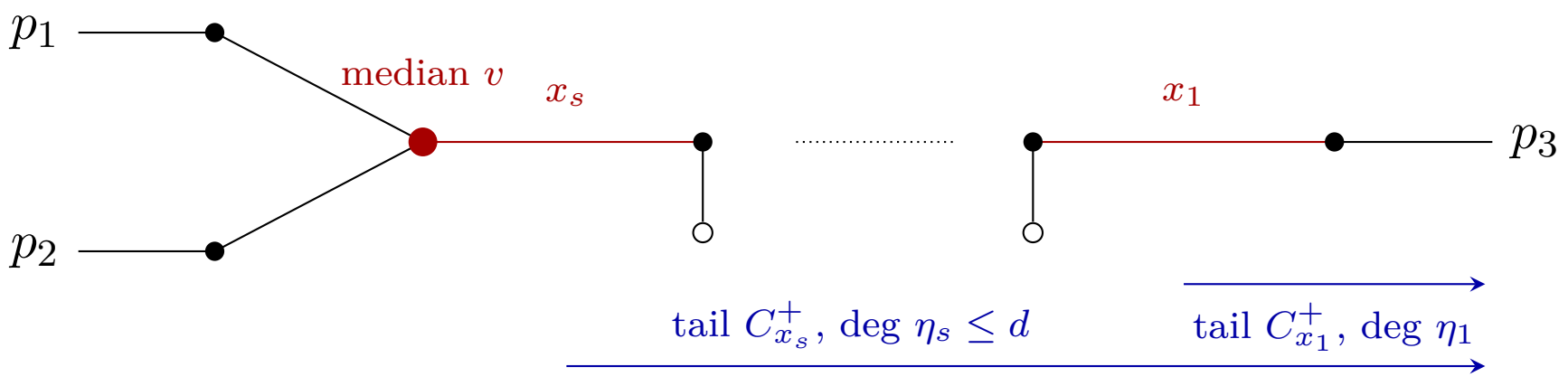

\paragraph{Separating nodes and the tail-degree order.}
For $0<\eta\leq d$, let $D_\eta\subset M$ be the reduced image of $\kappa_{(d-\eta,\eta)}:M_{3,d-\eta}\times_X M_{2,\eta}\to M$. Given a point $(C,p_1,p_2,p_3,h)$ of $M$, let $v$ be the median vertex of the three marked legs $p_1,p_2,p_3$ in the dual tree $\tau$. The separating nodes are precisely those corresponding to edges on the unique path from $p_3$ to $v$. Order them along this path as $x_1,\ldots,x_s$ (Figure~\ref{fig:separating}), let $C_{x_i}^{+}$ be the tail on the side of $p_3$, and set $\eta_i=\eta(x_i)=\deg(h|_{C_{x_i}^{+}})$ with $\eta_0=0$.

The first tail $C_{x_1}^{+}$, and each subtree between consecutive cuts $x_{i-1},x_i$ together with its lateral branches, has total degree $\eta_i-\eta_{i-1}$ and exactly $2$ external special points. If such a subtree has $l$ components and degree $\eta_i-\eta_{i-1}=0$, stability forces every component $L$ to carry at least $3$ special points, yielding
$$
3l\leq\sum_L\#\{\text{marks and nodes on } L\}=2(l-1)+2=2l,
$$
a contradiction. Hence, in the effective cone order,
$$
\eta_i-\eta_{i-1}>0\qquad(1\leq i\leq s)\qquad\Longrightarrow\qquad
0<\eta_1<\cdots<\eta_s\leq d.
$$
In particular, a tail-degree label $\eta$ singles out at most one node in any fiber. \'Etale locally, the relative singular locus is
$\coprod_{e\in E(\tau)}V(t_e)$. Partial normalization along each such node gives two proper flat families, so the marking partition and the curve classes on both sides are locally constant. Thus $D_{\eta_j}$ and $V(t_{\eta_j})$ have the same support. Since both are reduced and the smoothing parameters are independent, we have locally
$$
\mathcal{I}_{D_{\eta_j}}=(t_{\eta_j}),\qquad
\mathcal{I}_D=\bigcap_{j=1}^s(t_{\eta_j})=(t_{\eta_1}\cdots t_{\eta_s}),
$$
so each $D_\eta$ is smooth and $D$ has simple normal crossings.

And for any nonempty intersection $\bigcap_{i=1}^kD_{\eta_i}$ with $0<\eta_1<\cdots<\eta_k\leq d$ (and $\eta_0=0$), subtracting adjacent tail degrees reads off the chain from inputs to output:
$$
d_0=d-\eta_k,\qquad
d_j=\eta_{k-j+1}-\eta_{k-j}\quad(1\leq j\leq k),\qquad
\eta_i=d_{k-i+1}+\cdots+d_k.
$$
Let $Z=\bigcap_{i=1}^k D_{\eta_i}$ with its scheme-theoretic
structure. By the local equations established,
$$
\mathcal I_Z
=\sum_{i=1}^k\mathcal I_{D_{\eta_i}}
=(t_{\eta_1},\ldots,t_{\eta_k}).
$$
For any family $(C,p_1,p_2,p_3,h)$ over $S\to Z$, put
$\Sigma=\operatorname{Sing}(C/S)$. \'Etale locally near
the node of label $\eta_i$, we have
$$
xy=t_{\eta_i},\qquad
\Sigma=V(x,y)\simeq V(t_{\eta_i})=S,
$$
so each selected node defines a local section $s_i$.
Since $\Sigma\to S$ is unramified, its diagonal is an open
immersion. On any overlap $U$, two such sections $s_i,s_i'$
of the same label satisfy
$$
E_i=(s_i,s_i')^{-1}(\Delta_{\Sigma/S})\subseteq U
\quad\text{open},\qquad
|E_i|=|U|
\quad\Longrightarrow\quad
E_i=U
\quad\Longrightarrow\quad
s_i=s_i'.
$$
Thus the sections descend to $S$, and the marking $p_3$
distinguishes their two branches.

Partial normalization $\nu:\widetilde C\to C$ along these
sections commutes with arbitrary base change, and gluing
the paired markings recovers the original family
\cite[\S~5.1, (5.1)--(5.2)]{ACGS25}.
For each pair of new markings $a_i^\pm$, we have
$$
\nu\circ a_i^+=s_i=\nu\circ a_i^-,
\qquad
(h\circ\nu)\circ a_i^+
=h\circ s_i
=(h\circ\nu)\circ a_i^-.
$$
Each cut replaces a node by a marking on either branch,
preserving stability. Hence cutting defines an $S$-point
of $C_{\mathbf d}$.

Every isomorphism $\phi$ of marked stable maps preserves
the labelled nodes and their two sides, inducing
$$
\phi\circ s_i=s_i'
\quad\Longrightarrow\quad
\widetilde\phi\circ a_i^\pm=(a_i')^\pm.
$$
Conversely, gluing gives $t_{\eta_i}=0$ for every $i$.
Thus, naturally in $S$,
$$
\operatorname{cut}_S\circ\kappa_{\mathbf d,S}
\simeq\operatorname{id}_{C_{\mathbf d}(S)},
\qquad
\kappa_{\mathbf d,S}\circ\operatorname{cut}_S
\simeq\operatorname{id}_{Z(S)}.
$$
We obtain an isomorphism of stacks
\begin{equation}\label{eq:chain-int}
C_{\mathbf{d}}\xrightarrow[\ \sim\ ]{\ \kappa_{\mathbf{d}}\ }\bigcap_{i=1}^kD_{\eta_i},\qquad
\mathcal{I}_{\bigcap_iD_{\eta_i}}=(t_{\eta_1},\ldots,t_{\eta_k})\text{ locally}.
\end{equation}

\begin{proof}[Proof of Proposition~\ref{prop:boundary}]

Let $D^{[k]}$ denote the disjoint union of all nonempty intersections of $k$ distinct labelled divisors. In the complex below, $\mathcal{O}_{D^{[k]}}$ denotes its pushforward along the natural map $D^{[k]}\to M$. The alternating restriction complex
$$
0\longrightarrow\mathcal{O}_M(-D)\longrightarrow\mathcal{O}_M\longrightarrow\mathcal{O}_{D^{[1]}}
\longrightarrow\mathcal{O}_{D^{[2]}}\longrightarrow\cdots
$$
is exact locally for coordinate hyperplanes. Since tail degrees strictly order each nonempty intersection, \eqref{eq:chain-int} identifies each nonempty intersection indexed by $k$ distinct labels in $D^{[k]}$ with a unique chain $C_{\mathbf{d}}$ of length $k+1$. Thus in $K_T(M)$,
$$
[\mathcal{O}_M(-D)]=\sum_{\mathbf{d}=(d_0,\ldots,d_k)}(-1)^k(\kappa_{\mathbf{d}})_*[\mathcal{O}_{C_{\mathbf{d}}}].
$$
Tensoring with $I=\operatorname{ev}_1^*E_u\otimes\operatorname{ev}_2^*E_v\otimes\operatorname{ev}_3^*\xi_w$, applying the projection formula for $\kappa_{\mathbf{d}}$, and using \eqref{eq:chain-sum} yields
$$
\chi_T\bigl(M,\mathcal{O}_M(-D)\otimes I\bigr)=\sum_{\mathbf{d}}(-1)^k\chi_T\bigl(C_{\mathbf{d}},\kappa_{\mathbf{d}}^*I\bigr)=N_{uv}^{w,d}.
\eqno\hbox{\qedhere}
$$
\end{proof}

\begin{remark}[Coarse moduli spaces and tame base change]
Let $P=M_{3,d_0}\times M_{2,d_1}\times\cdots\times M_{2,d_k}$ with coarse map $p:P\to P_c$, and let $C_{\mathbf{d},c}\subset P_c$ be the preimage of the product diagonal $X^k\hookrightarrow(X\times X)^k$ under the descended attaching evaluations $\operatorname{ev}_{\mathrm{att},c}$. By definition of the fiber products, the left square below is Cartesian:
$$
\begin{tikzcd}[column sep=3.2em,row sep=1.9em]
C_{\mathbf{d}}\arrow[r,hook,"\iota_{\mathbf{d}}"]\arrow[d,"c"']\arrow[dr,phantom,"\lrcorner" description]
  & P\arrow[r,"\operatorname{ev}_{\mathrm{att}}"]\arrow[d,"p"] & (X\times X)^k\arrow[d,equal]\\
C_{\mathbf{d},c}\arrow[r,hook,"\iota_c"'] & P_c\arrow[r,"{\operatorname{ev}_{\mathrm{att},c}}"'] & (X\times X)^k
\end{tikzcd}
$$
Since proper Deligne--Mumford stacks in characteristic zero have finite, linearly reductive geometric stabilizers, they are tame; tame base change \cite[Theorem~3.2 and Corollary~3.3]{AOV08} identifies $c$ as the coarse map with $Rc_*\mathcal{O}_{C_{\mathbf{d}}}\simeq\mathcal{O}_{C_{\mathbf{d},c}}$. Writing $I_c$ for the descended class on $C_{\mathbf{d},c}$ satisfying $Lc^*I_c=\kappa_{\mathbf{d}}^*I$, the projection formula gives $\chi_T(C_{\mathbf{d}},\kappa_{\mathbf{d}}^*I)=\chi_T(C_{\mathbf{d},c},I_c)$.
\end{remark}

\section{Coefficient Extraction and the Mixed Incidence Stack}

\subsection{Extracting a Taylor Coefficient via Flat Base Change}

Fix $u,v,w,d$ and set $N=N_{uv}^{w,d}$. The center $Z(G)$ acts trivially on $X$, hence on $M$ and on the natural linearizations of Schubert structure sheaves and boundary ideals. By Proposition~2.1, $N$ lies in the character ring of the adjoint torus $T_{\mathrm{ad}}=T/Z(G)$, whose character lattice is the root lattice:
$$
N\in R(T_{\mathrm{ad}})=\mathbb{Z}[e^{\pm\alpha_1},\ldots,e^{\pm\alpha_r}]
=\mathbb{Z}[(1+x_1)^{\pm1},\ldots,(1+x_r)^{\pm1}],\qquad x_i=e^{-\alpha_i}-1.
$$
For a multi-index $J=(j_1,\ldots,j_r)\in\mathbb{Z}_{\geq0}^r$, write $x^J=\prod_i x_i^{j_i}$, $|J|=\sum_i j_i$, and $[x^J]N$ for the Taylor coefficient at $x=0$.

Consider the principal $T_{\mathrm{ad}}$-bundle
$$
E_J=\prod_{i=1}^r(\mathbb{C}^{j_i+1}\setminus\{0\})
\longrightarrow S=\prod_{i=1}^r\mathbb{P}^{j_i},\qquad
(v_i)_i\cdot t=(\alpha_i(t)^{-1}v_i)_i.
$$
For any left $T_{\mathrm{ad}}$-space $V$, form the associated bundle $\overline{V}=E_J\times^{T_{\mathrm{ad}}}V$, where $(e,v)\sim(e\cdot t,t^{-1}v)$. The associated-bundle ring homomorphism $\Theta_J:R(T_{\mathrm{ad}})\to K(S)$ sends $e^\mu$ to the class of $\mathcal{L}_\mu=E_J\times^{T_{\mathrm{ad}}}\mathbb{C}_\mu$. Let $\mathcal{O}_i(k)$ be the pullback of $\mathcal{O}_{\mathbb{P}^{j_i}}(k)$ from the $i$-th factor of $S$. For $\mu=-\alpha_i$, the map $[(v_j)_j,z]\mapsto zv_i$ is well-defined and identifies $\mathcal{L}_{-\alpha_i}$ with the tautological line bundle on the $i$-th factor:
$$
\mathcal{L}_{-\alpha_i}\simeq\mathcal{O}_i(-1),\qquad
\Theta_J(x_i)=[\mathcal{O}_i(-1)]-1.
$$
Let $H_i\subset S$ be the preimage of a hyperplane in the $i$-th factor if $j_i>0$, and $H_i=\emptyset$ if $j_i=0$. Set $B_J=\bigcup_{i=1}^r H_i$ with its reduced structure. We can use the ring homomorphism $\Theta_J$ to get the $(-1)^{|J|}[x^J]N$ from the ordinary Euler character.istic.

\begin{lemma}[Coefficient pairing \cite{AGM11}]\label{lem:coeff}
For every $F\in R(T_{\mathrm{ad}})$,
\begin{equation}\label{eq:coeff}
\chi\bigl(S,\Theta_J(F)\otimes\mathcal{O}_S(-B_J)\bigr)=(-1)^{|J|}[x^J]F.
\end{equation}
\end{lemma}

\begin{proof}
Since $\mathcal{O}_S(-B_J)\simeq\boxtimes_{i=1}^r L_i$ where $L_i=\mathcal{O}_{\mathbb{P}^{j_i}}(-1)$ for $j_i>0$ and $L_i=\mathcal{O}_{\mathbb{P}^0}$ for $j_i=0$, K\"unneth multiplicativity reduces \eqref{eq:coeff} to a single factor $\mathbb{P}^j$. When $j=0$, $S$ is a point, $B_J=\emptyset$, and $\Theta_0(x)=0$, giving $\chi(\mathrm{pt},\Theta_0(x^k))=\delta_{k0}=(-1)^0\delta_{k0}$.

When $j>0$, write $L=[\mathcal{O}_{\mathbb{P}^j}(-1)]$, so $\Theta_j(x)=L-1$ and $[\mathcal{O}_{\mathbb{P}^j}(-H)]=L$. From $0\to\mathcal{O}(-1)\to\mathcal{O}\to\mathcal{O}_H\to0$ we get $1-L=[\mathcal{O}_H]$, and iterating gives $(1-L)^k=[\mathcal{O}_{\mathbb{P}^{j-k}}]$ for $0\leq k\leq j$ (and $0$ for $k>j$). Therefore, for $0\leq k\leq j$,
$$
\chi\bigl(\mathbb{P}^j,(L-1)^k L\bigr)=(-1)^k\chi\bigl(\mathbb{P}^{j-k},\mathcal{O}_{\mathbb{P}^{j-k}}(-1)\bigr)=(-1)^j\delta_{kj},
$$
since $\chi(\mathbb{P}^m,\mathcal{O}(-1))$ vanishes for $m\geq1$ and equals $1$ for $m=0$ and for $k>j$, both sides vanish since $(L-1)^k=0$. Taking products gives \eqref{eq:coeff} for polynomials. Because $\Theta_J(x_i)^{j_i+1}=0$, we have $(1+\Theta_J(x_i))^{-1}=\sum_{k=0}^{j_i}(-1)^k\Theta_J(x_i)^k$, which matches Taylor truncation at $x=0$, so \eqref{eq:coeff} holds for all Laurent characters $F\in R(T_{\mathrm{ad}})$.
\end{proof}

\paragraph{Flat base change along the mixing projection.}
Let $p:\overline{M}\to S$ be the projection and set
$$
\mathcal{A}=\mathcal{O}_M(-D)\otimes\operatorname{ev}_1^*E_u\otimes\operatorname{ev}_2^*E_v\otimes\operatorname{ev}_3^*\xi_w,\qquad
L_D=\mathcal{O}_{\overline{M}}(-\overline{D})\otimes p^*\mathcal{O}_S(-B_J).
$$
Let $\overline{\mathcal{A}}$ denote the complex on $\overline{M}$ associated to an equivariant representative of $\mathcal{A}$. Over a trivializing open subset $U\subset S$ of $E_J$, the restriction of $p$ sits in the flat base-change square (with structure morphisms $a_U,a_M$ to $\operatorname{Spec}\mathbb{C}$):
\begin{equation}\label{eq:flat-bc}
\begin{tikzcd}
U\times M \arrow[r,"{\operatorname{pr}_M}"] \arrow[d,"{\operatorname{pr}_U}"'] \arrow[dr,phantom,"\lrcorner",very near start] & M \arrow[d,"{a_M}"] \\
U \arrow[r,"{a_U}"'] & \operatorname{Spec}\mathbb{C}
\end{tikzcd}
\end{equation}
Since $a_U$ is flat over $\mathbb{C}$, flat base change yields $(Rp_*\overline{\mathcal{A}})|_U\simeq R(\operatorname{pr}_U)_*(\operatorname{pr}_M^*\mathcal{A})\simeq\mathcal{O}_U\otimes_{\mathbb{C}}R\Gamma(M,\mathcal{A})$. Because $M$ is proper over $\mathbb{C}$, each hypercohomology space $\mathbb{H}^j(M,\mathcal{A})$ is finite-dimensional. On overlaps $U_\alpha\cap U_\beta$, the transition functions of $R^j p_*\overline{\mathcal{A}}$ are induced by the $T_{\mathrm{ad}}$-action on $\mathbb{H}^j(M,\mathcal{A})$, giving $R^j p_*\overline{\mathcal{A}}\simeq E_J\times^{T_{\mathrm{ad}}}\mathbb{H}^j(M,\mathcal{A})$. Hence in $K(S)$,
$$
[Rp_*\overline{\mathcal{A}}]=\sum_j(-1)^j\bigl[E_J\times^{T_{\mathrm{ad}}}\mathbb{H}^j(M,\mathcal{A})\bigr]
=\Theta_J\bigl(\chi_T(M,\mathcal{A})\bigr)=\Theta_J(N).
$$
Applying Lemma~\ref{lem:coeff} to $N$ and the projection formula to $p:\overline{M}\to S$ (writing $\overline{\operatorname{ev}}_i:\overline{M}\to\overline{X}$ for the mixed evaluations) yields
\begin{equation}\label{eq:mixed-chi}
\begin{aligned}
(-1)^{|J|}[x^J]N
&=\chi\bigl(S,Rp_*\overline{\mathcal{A}}\otimes\mathcal{O}_S(-B_J)\bigr)\\
&=\chi\bigl(\overline{M},L_D\otimes\overline{\operatorname{ev}}_1^*\overline{E}_u\otimes\overline{\operatorname{ev}}_2^*\overline{E}_v\otimes\overline{\operatorname{ev}}_3^*\overline{\xi}_w\bigr).
\end{aligned}
\end{equation}

\begingroup
\setlength{\abovedisplayskip}{7pt plus 2pt minus 2pt}
\setlength{\belowdisplayskip}{7pt plus 2pt minus 2pt}
\subsection{The Incidence Stack \texorpdfstring{$Y$}{Y} and Its SNC Boundary}

The formula we have obtained requires us to consider three Schubert insertions $\overline{E}_u, \overline{E}_v$ and $\overline{\xi}_w$. We realize the three insertions in \eqref{eq:mixed-chi} on a single fiber product using Bott--Samelson resolutions. For a reduced word $w=s_{i_1}\cdots s_{i_k}$ and minimal parabolics $P_{i_a}$, define
$$
Z_w=P_{i_1}\times^B\cdots\times^B P_{i_k}/B,\qquad
r_w([p_1,\ldots,p_k])=p_1\cdots p_k B,\qquad
\partial Z_w=\bigcup_{a=1}^k\{p_a\in B\}.
$$
The boundary $\partial Z_w$ has simple normal crossings, and $r_w$ restricts to an isomorphism $Z_w\setminus\partial Z_w\xrightarrow{\sim} BwB/B$. Translating by a representative of $w_0$ yields opposite resolutions $r_u:Z^u\to X$ and $r_v:Z^v\to X$ of $X^u$ and $X^v$. By rational singularities of Schubert varieties and \cite[proof of Lemma~4]{Brion02},
\begin{equation}\label{eq:bs-push}
\begin{gathered}
R(r_u)_*\mathcal{O}_{Z^u}\simeq\mathcal{O}_{X^u},\qquad
R(r_v)_*\mathcal{O}_{Z^v}\simeq\mathcal{O}_{X^v},\\
\bigl[R(r_w)_*\mathcal{O}_{Z_w}(-\partial Z_w)\bigr]=\xi_w\qquad\text{in }K_T(X).
\end{gathered}
\end{equation}

Let $U^+$ be the unipotent radical of $B$. Using the conjugation action of $T_{\mathrm{ad}}$ on $U^+$, form $\mathcal{U}=E_J\times^{T_{\mathrm{ad}}}U^+$, $\Gamma_0=H^0(S,\mathcal{U})$, and $\Gamma=\Gamma_0^2$. Over $S$, set
$$
\mathcal{W}=\overline{X}\times_S\overline{X}\times_S\overline{X},\qquad
Z=\overline{Z^u}\times_S\overline{Z^v}\times_S\overline{Z_w},\qquad
f=(\overline{\operatorname{ev}}_1,\overline{\operatorname{ev}}_2,\overline{\operatorname{ev}}_3):\overline{M}\longrightarrow\mathcal{W}.
$$
For $\gamma=(\gamma_1,\gamma_2)\in\Gamma$, define
\begin{equation}\label{eq:inc-def}
r_\gamma=(\gamma_1\overline{r}_u,\gamma_2\overline{r}_v,\overline{r}_w):Z\longrightarrow\mathcal{W},\qquad
Y=\overline{M}\times_{\mathcal{W}}Z.
\end{equation}
Over $s\in S$, points of $Y$ satisfy the incidence conditions
$$
\bigl(h(p_1),h(p_2),h(p_3)\bigr)=
\bigl(\gamma_1(s)r_u(z_u),\gamma_2(s)r_v(z_v),r_w(z_w)\bigr).
$$
Let $\pi:Y\to\overline{M}$, $\psi:Y\to Z$, and $\operatorname{pr}_w:Z\to\overline{Z_w}$ be the projections, and set $q=p\circ\pi:Y\to S$. Take scheme-theoretic inverse images
$$
D_Y=\pi^{-1}(\overline{D}),\qquad
\partial Z_{w,Y}=(\operatorname{pr}_w\circ\psi)^{-1}(\overline{\partial Z_w}),\qquad
B_{J,Y}=q^{-1}(B_J),
$$
and define the reduced boundary divisor $\Delta=(D_Y\cup\partial Z_{w,Y}\cup B_{J,Y})_{\mathrm{red}}$.

\begin{proposition}[Smoothness and SNC boundary of $Y$]\label{prop:Y-smooth}
For general $\gamma=(\gamma_1,\gamma_2)\in\Gamma$, the incidence stack $Y$ is a smooth proper Deligne--Mumford stack, empty or of pure dimension
\begin{equation}\label{eq:dimY}
m=|J|+\int_d c_1(TX)-\ell(u)-\ell(v)+\ell(w).
\end{equation}
The divisor $\Delta$ has simple normal crossings on $Y$. Every irreducible component of $Y$ contains a dense open subset on which the source curve is smooth, all three resolution points lie in their open cells, and $q(y)\notin B_J$.
\end{proposition}

\begin{proof}
Put $n=\dim X$. We construct universal incidence stacks for all boundary strata via two successive smooth base changes, then apply generic smoothness.

\textbf{Step 1: Smoothness of the translated input map.}
For every positive root $\beta=\sum_{i=1}^r b_i\alpha_i>0$, all $b_i\geq0$, so the root line bundle $\mathcal{L}_\beta=\mathcal{O}_S(b_1,\ldots,b_r)$ is globally generated. Ordered root subgroup coordinates \cite[\S\S6, 9]{AGM11} identify evaluation of sections at $s\in S$ (as a morphism of varieties) with
$$
\Gamma_0\simeq\prod_{\beta>0}H^0(S,\mathcal{L}_\beta)\longrightarrow\prod_{\beta>0}(\mathcal{L}_\beta)_s\simeq\mathcal{U}_s.
$$
Global generation makes each factor a surjective linear map, so $\Gamma_0$ is an affine space and evaluation at $s$ is smooth and surjective.

Let $Q$ be an opposite Bott--Samelson resolution or one of its boundary strata, with map $r_Q:Q\to X$. Write $\mathfrak{n}^+=\operatorname{Lie}(U^+)$, $\mathfrak{b}^-=\operatorname{Lie}(B^-)$, and $\mathfrak{g}=\operatorname{Lie}(G)$, and consider
$$
U^+\times Q\longrightarrow X,\qquad (h,z)\longmapsto h r_Q(z).
$$
Let $\rho_x:\mathfrak g\to T_xX$ be the infinitesimal action
at $x=hr_Q(z)$. The image of the differential at $(h,z)$
contains $\rho_x(\mathfrak n^+)$ from the first factor and $\rho_x(\operatorname{Ad}_h\mathfrak b^-)$ from the $B^-$-action on $Q$. Since
$$
\operatorname{Ad}_{h^{-1}}\bigl(\mathfrak{n}^+ + \operatorname{Ad}_h\mathfrak{b}^-\bigr)=\mathfrak{n}^++\mathfrak{b}^-=\mathfrak{g},
$$
these span $T_{hr_Q(z)}X$, so the action map is smooth. Composing with section evaluation in a local trivialization of $E_J$ shows that the translated input map over $S$ is smooth.

\textbf{Step 2: Two smooth base-change squares for strata incidences.}
Let $S'\subset S$ be a base stratum of codimension $c_J$, $M_\tau\subset M$ a labelled tree stratum with $c_M$ nodes (codimension $c_M$), and $Q_u,Q_v,Q_w$ mixed resolution strata over $S'$ of fiber codimensions $c_u,c_v,c_w$. Write $X'=\overline{X}|_{S'}$ and $M'=\overline{M}_\tau|_{S'}$.

Imposing the output condition gives the Cartesian square
\begin{equation}\label{eq:inc-sq1}
\begin{tikzcd}[column sep=large]
I_w=M'\times_{X'}Q_w \arrow[r,"{\operatorname{pr}_{M'}}"] \arrow[d,"{\operatorname{pr}_{Q_w}}"'] \arrow[dr,phantom,"\lrcorner",very near start] & M' \arrow[d,"{\overline{\operatorname{ev}}_3\ \text{(smooth)}}"] \\
Q_w \arrow[r,"{\overline{r}_w|_{Q_w}}"'] & X'
\end{tikzcd}
\end{equation}
Since $\operatorname{ev}_3$ is smooth on $M_\tau$ (Section~2), base change makes $\operatorname{pr}_{Q_w}$ smooth; because $Q_w$ is smooth, $I_w$ is smooth of dimension $\dim M'+\dim Q_w-\dim X'$.

Next, define $\theta:\Gamma\times(Q_u\times_{S'}Q_v)\to X'\times_{S'}X'$ in a local trivialization over $s\in S'$ by $(\gamma,z_u,z_v)\mapsto(\gamma_1(s)r_u(z_u),\gamma_2(s)r_v(z_v))$. Because $\gamma_1,\gamma_2$ vary independently, Step~1 implies that $\theta$ is smooth. Imposing both input conditions gives a second Cartesian square:
\begin{equation}\label{eq:inc-sq2}
\begin{tikzcd}[column sep=huge]
I_{\mathbf{c}} \arrow[r,"{\operatorname{pr}_2}"] \arrow[d,"{\operatorname{pr}_1}"'] \arrow[dr,phantom,"\lrcorner",very near start] & \Gamma\times(Q_u\times_{S'}Q_v) \arrow[d,"{\theta\ \text{(smooth)}}"] \\
I_w \arrow[r,"{(\overline{\operatorname{ev}}_1,\overline{\operatorname{ev}}_2)\circ\operatorname{pr}_{M'}}"'] & X'\times_{S'}X'
\end{tikzcd}
\end{equation}
By smooth base change, $\operatorname{pr}_1:I_{\mathbf{c}}\to I_w$ is smooth, and therefore $I_{\mathbf{c}}$ is smooth. Assume $I_{\mathbf c}$ is nonempty. Setting $|\mathbf{c}|=c_J+c_M+c_u+c_v+c_w$ and counting the base $S'$ once gives
$$
\begin{aligned}
\dim I_{\mathbf{c}}&=\dim\Gamma+(|J|-c_J)+\Bigl(n+\int_d c_1(TX)-c_M\Bigr)\\
&\qquad +\bigl(n-\ell(u)-c_u\bigr)+\bigl(n-\ell(v)-c_v\bigr)+\bigl(\ell(w)-c_w\bigr)-n-2n\\
&=\dim\Gamma+m-|\mathbf{c}|.
\end{aligned}
$$
We now apply \eqref{eq:inc-sq1} and \eqref{eq:inc-sq2}
without stratum restrictions, taking the full spaces
$\overline{M},\overline{Z_w},\overline{Z^u},\overline{Z^v}$ over $S$. The first base change gives a smooth morphism $\overline{M}\times_{\overline{X}}\overline{Z_w}
\longrightarrow \overline{Z_w}$,
since $\overline{\operatorname{ev}}_3$ is smooth.
Hence $\overline{M}\times_{\overline{X}}\overline{Z_w}$
is smooth. The second base change along $\theta_{\mathrm{tot}}:
\Gamma\times(\overline{Z^u}\times_S\overline{Z^v})
\longrightarrow
\overline{X}\times_S\overline{X}$
shows that $I_{\mathrm{tot}}$ is smooth.
If $I_{\mathrm{tot}}$ is nonempty, the same dimension count gives $\dim I_{\mathrm{tot}}=\dim\Gamma+m$.

\textbf{Step 3: Finiteness of strata and generic smoothness.}
Choose an ample integral divisor $H$ on $X$ and put $D_H=\int_d H$. If $v_+,v_0$ count positive-degree and contracted vertices of a dual tree in $M$, then $v_+\leq D_H$ and stability with $3$ markings yields
$$
3v_0\leq2(v_++v_0-1)+3\quad\Longrightarrow\quad v_0\leq2v_++1\leq2D_H+1.
$$
Since the simple coroot coordinates of every vertex degree lie between $0$ and those of $d$, there are only finitely many degree-labelled trees, resolution strata, and base strata. Applying generic smoothness in characteristic zero (on an \'etale atlas) simultaneously to the projection $I_{\mathrm{tot}}\to\Gamma$ and to the dominant components of the finitely many strata incidences $I_{\mathbf{c}}\to\Gamma$ (while removing the closures of images of all nondominant components) produces a common dense open subset of $\Gamma$. Fix $\gamma$ in this open subset. The fiber $(I_{\mathrm{tot}})_\gamma$ is the entire incidence stack $Y$, so $Y$ is empty or smooth of pure dimension $m$; independently, every stratum fiber $(I_{\mathbf{c}})_\gamma$ is empty or smooth of pure dimension $m-|\mathbf{c}|$.

\textbf{Step 4: Local regular parameters and SNC crossings.}
Work on an \'etale chart at a closed point $y\in Y$. Let $t_1,\ldots,t_b$ be the pullbacks of the local defining equations of all tree, resolution, and base boundary branches passing through $y$. Their common zero locus is locally the stratum $(I_{\mathbf{c}})_\gamma$ through $y$, with $|\mathbf{c}|=b$. Hence
$$
\begin{aligned}
T_y(I_{\mathbf{c}})_\gamma&=\ker\bigl((dt_1,\ldots,dt_b):T_yY\longrightarrow\mathbb{C}^b\bigr),\\
\operatorname{rank}(dt_1,\ldots,dt_b)&=\dim T_yY-\dim T_y(I_{\mathbf{c}})_\gamma=m-(m-b)=b.
\end{aligned}
$$
Thus $t_1,\ldots,t_b$ extend to regular parameters $t_1,\ldots,t_b,v_1,\ldots,v_{m-b}$ at $y$. If $I_\Delta\subset\{1,\ldots,b\}$ indexes the branches from $D_Y,\partial Z_{w,Y},B_{J,Y}$, the completed local ring and ideal of $\Delta$ are
$$
\left(\mathbb{C}[[t_1,\ldots,t_b,v_1,\ldots,v_{m-b}]],\quad
\left(\prod_{i\in I_\Delta}t_i\right)\right).
$$
At $y$, separating nodes have distinct tail degrees (Section~2), output branches correspond to distinct positions in the reduced word for $w$, and base hyperplanes come from distinct factors of $S$. Hence each labelled divisor has at most one local branch at $y$, so $\Delta$ has simple normal crossings. Every nonopen stratum has dimension at most $m-1$, so its complement is dense in each component. Finally, $Y$ is closed in the proper Deligne--Mumford stack $\overline{M}\times_S Z$ (as the preimage of the relative diagonal of $\mathcal{W}/S$), hence proper.
\end{proof}

\subsection{The Boundary Euler Characteristic via Tor-Independent Base Change}

\begin{proposition}[Boundary Euler characteristic]\label{prop:Y-chi}
For a general pair of sections $\gamma=(\gamma_1,\gamma_2)\in\Gamma$ as in Proposition~\ref{prop:Y-smooth},
\begin{equation}\label{eq:Y-chi}
(-1)^{|J|}[x^J]N_{uv}^{w,d}=\chi\bigl(Y,\mathcal{O}_Y(-\Delta)\bigr).
\end{equation}
\end{proposition}

\begin{proof}
Set $K=\operatorname{pr}_w^*\mathcal{O}_{\overline{Z_w}}(-\overline{\partial Z_w})$ on $Z$. By \eqref{eq:inc-def}, $Y$ fits into two equivalent Cartesian squares (with common evaluation $\operatorname{ev}_Y=f\circ\pi=r_\gamma\circ\psi$):
\begin{equation}\label{eq:Y-sq}
\begin{tikzcd}[column sep=large]
Y \arrow[r,"{\psi}"] \arrow[d,"{\pi}"'] \arrow[dr,phantom,"\lrcorner",very near start] & Z \arrow[d,"{r_\gamma}"] \\
\overline{M} \arrow[r,"{f}"'] & \mathcal{W}
\end{tikzcd}
\qquad
\begin{tikzcd}[column sep=large]
Y \arrow[r,"{(\pi,\psi)}"] \arrow[d,"{\operatorname{ev}_Y}"'] \arrow[dr,phantom,"\lrcorner",very near start] & \overline{M}\times_S Z \arrow[d,"{(f,r_\gamma)}"] \\
\mathcal{W} \arrow[r,hook,"{\delta_{\mathcal{W}/S}}"'] & \mathcal{W}\times_S\mathcal{W}
\end{tikzcd}
\end{equation}

\textbf{Step 1: Tor-independent base change via Koszul resolution.}
Write $n=\dim X$. Since $\mathcal{W}\to S$ is smooth of relative dimension $3n$, the relative diagonal $\delta_{\mathcal{W}/S}:\mathcal{W}\hookrightarrow\mathcal{W}\times_S\mathcal{W}$ is a regular immersion of codimension $3n$. Because $\overline{M}$ and $Z$ are flat over $S$, pulling back the Koszul resolution of $\delta_{\mathcal{W}/S}$ to $\overline{M}\times_S Z$ computes the derived intersection $\overline{M}\times^{\mathbf{L}}_{\mathcal{W}} Z$.

Counting relative dimensions over $S$ gives
$$
\dim(\overline{M}\times_S Z)
=|J|+\Bigl(n+\int_d c_1(TX)\Bigr)+(n-\ell(u))+(n-\ell(v))+\ell(w)=m+3n.
$$
By Proposition~\ref{prop:Y-smooth}, every component of $Y$ has dimension $m$. Therefore, on a regular \'etale chart of $\overline{M}\times_S Z$, the $3n$ pulled-back equations have codimension $3n$ along $Y$ and thus form a regular sequence \cite[Tag 02JN]{Stacks}. The pulled-back Koszul complex resolves $\mathcal{O}_Y$ and is acyclic off $Y$, so both squares in \eqref{eq:Y-sq} are Tor-independent.

Choosing an \'etale atlas $U\to\overline{M}$, consider the \'etale pullback of the left square:
$$
\begin{tikzcd}[column sep=large]
Y\times_{\overline{M}}U \arrow[r,"{\text{\'etale}}"] \arrow[d,"{\pi_U}"'] \arrow[dr,phantom,"\lrcorner",very near start] & Y \arrow[r,"{\psi}"] \arrow[d,"{\pi}"'] \arrow[dr,phantom,"\lrcorner",very near start] & Z \arrow[d,"{r_\gamma}"] \\
U \arrow[r,"{\text{\'etale}}"'] & \overline{M} \arrow[r,"{f}"'] & \mathcal{W}
\end{tikzcd}
$$
Since $r_\gamma$ is proper and $K$ is invertible (so $L\psi^*K=\psi^*K$), Tor-independent base change \cite[Tag 08IB]{Stacks} yields
\begin{equation}\label{eq:tor-bc}
Lf^*R(r_\gamma)_*K\simeq R\pi_*L\psi^*K\simeq R\pi_*\psi^*K.
\end{equation}

\textbf{Step 2: $\mathbb{A}^1$-homotopy invariance of the translations.}
For $i=1,2$, use the ordered root coordinates of $\gamma_i\in\Gamma_0\simeq\prod_{\beta>0}H^0(S,\mathcal{L}_\beta)$ to define $\gamma_{i,t}=(t\gamma_{i,\beta})_{\beta>0}$ and the homotopy
$$
\begin{tikzcd}[column sep=huge]
\overline{X} \arrow[r,shift left=.65ex,"{i_0:\,x\mapsto(0,x)}"] \arrow[r,shift right=.65ex,"{i_1:\,x\mapsto(1,x)}"'] & \mathbb{A}^1\times\overline{X} \arrow[r,"{a:\,(t,x)\mapsto\gamma_{i,t}x}"] & \overline{X}.
\end{tikzcd}
$$
Since $\overline{X}$ is smooth, $\mathbb{A}^1$-homotopy invariance gives $i_0^*=i_1^*:K(\mathbb{A}^1\times\overline{X})\to K(\overline{X})$. Applying this to $a^*\eta$ for $\eta\in K(\overline{X})$ yields $\gamma_i^*\eta=\eta$ (as $a\circ i_0=\operatorname{id}_{\overline{X}}$ and $a\circ i_1=\gamma_i$), so $(\gamma_i)_*=(\gamma_i^{-1})^*$ acts trivially on $K(\overline{X})$. By \eqref{eq:bs-push}, the two translated input pushforwards remain $\overline{E}_u$ and $\overline{E}_v$.

\textbf{Step 3: Relative exterior product via flat base change over $S$.}
Factor $r_\gamma=(\gamma_1\overline{r}_u,\gamma_2\overline{r}_v,\overline{r}_w)$ into three single-factor pushforwards over $S$:
{\small
$$
\overline{Z^u}\times_S\overline{Z^v}\times_S\overline{Z_w}
\xrightarrow{\gamma_1\overline{r}_u\times\operatorname{id}\times\operatorname{id}}
\overline{X}\times_S\overline{Z^v}\times_S\overline{Z_w}
\xrightarrow{\operatorname{id}\times\gamma_2\overline{r}_v\times\operatorname{id}}
\overline{X}\times_S\overline{X}\times_S\overline{Z_w}
\xrightarrow{\operatorname{id}\times\operatorname{id}\times\overline{r}_w}\mathcal{W}.
$$
}
Because $\overline{Z^u},\overline{Z^v},\overline{Z_w}$ and $\overline{X}$ are smooth (hence flat) over $S$, each step is computed by a flat base-change square (shown below for the final step, with $W_{12}=\overline{X}\times_S\overline{X}$):
$$
\begin{tikzcd}[column sep=large]
W_{12}\times_S\overline{Z_w} \arrow[r,"{\operatorname{pr}_2}"] \arrow[d,"{\operatorname{id}_{W_{12}}\times_S\overline{r}_w}"'] \arrow[dr,phantom,"\lrcorner",very near start] & \overline{Z_w} \arrow[d,"{\overline{r}_w}"] \\
W_{12}\times_S\overline{X} \arrow[r,"{\operatorname{pr}_2\ \text{(flat)}}"'] & \overline{X}
\end{tikzcd}
$$
Flat base change, the projection formula, and \eqref{eq:bs-push} yield $[R(r_\gamma)_*K]=\overline{E}_u\boxtimes_S\overline{E}_v\boxtimes_S\overline{\xi}_w$ in $K(\mathcal{W})$. Substituting into \eqref{eq:tor-bc} and pulling back along $f=(\overline{\operatorname{ev}}_1,\overline{\operatorname{ev}}_2,\overline{\operatorname{ev}}_3)$ gives
\begin{equation}\label{eq:push-I}
[R\pi_*\psi^* K]=\overline{\operatorname{ev}}_1^*\overline{E}_u\otimes\overline{\operatorname{ev}}_2^*\overline{E}_v\otimes\overline{\operatorname{ev}}_3^*\overline{\xi}_w\qquad\text{in }K(\overline{M}).
\end{equation}

\textbf{Step 4: Combining local boundary ideals.}
In the local regular parameters $t_1,\ldots,t_b$ of Proposition~\ref{prop:Y-smooth}, let $I_D,I_B,I_w$ be the pairwise disjoint subsets indexing the separating, base, and output branches (with union $I_\Delta$). Trivializing the ideals locally gives
{\small
$$
\pi^*L_D=\left(\prod_{i\in I_D\cup I_B}t_i\right),\quad
\psi^*K=\left(\prod_{i\in I_w}t_i\right),\quad
\pi^*L_D\otimes\psi^*K=\left(\prod_{i\in I_\Delta}t_i\right)=\mathcal{O}_Y(-\Delta).
$$
}
Because $t_1,\ldots,t_b$ form part of a regular system of parameters, $D_Y,B_{J,Y},\partial Z_{w,Y}$ are reduced and share no common components, so every branch appears with multiplicity $1$. Substituting \eqref{eq:push-I} into \eqref{eq:mixed-chi} and applying the projection formula for $\pi$ finishes the proof:
$$
\begin{aligned}
(-1)^{|J|}[x^J]N
&=\chi\bigl(\overline{M},L_D\otimes R\pi_*\psi^* K\bigr)
=\chi\bigl(Y,\pi^*L_D\otimes\psi^*K\bigr)
=\chi\bigl(Y,\mathcal{O}_Y(-\Delta)\bigr).
\end{aligned}
\eqno\hbox{\qedhere}
$$
\end{proof}

\endgroup

\section{Graph-Space Boundaries and Vanishing}

To obtain vanishing for $\mathcal{O}_{Y}(-\Delta)$, it suffices to construct an effective big and nef Cartier divisor $A$ with reduced support $\Delta$ (allowing multiplicities) and pass to an $n$-th root stack along the components of $\Delta$. Under the graph-space contraction of the anticanonical embedding, evaluation at $\infty$ vanishes precisely when an output tail is present (detecting $D_Y$), and otherwise recovers the output evaluation, where an extremal functional $p_w$ detects $\partial Z_{w,Y}$.

\subsection{The Anticanonical Polarization and Extremal Sections}

Let $2\rho=\sum_{\alpha>0}\alpha$ (positive roots relative to $B$), and put $L_\mu=G\times^B\mathbb{C}_{-\mu}$ for an integral weight $\mu$. On the root $\mathrm{SL}_2$ for $\alpha_i$, the fiber at $eB$ has character $z\mapsto z^{-\langle\mu,\alpha_i^\vee\rangle}$. Since $z\mapsto z^{-1}$ defines $\mathcal{O}(1)$ on $X_{s_i}\simeq\mathbb{P}^{1}$,
$$
L_\mu|_{X_{s_i}}\simeq\mathcal{O}_{\mathbb{P}^{1}}(\langle\mu,\alpha_i^\vee\rangle),
\qquad
\deg_d L_\mu=\sum_{i=1}^{r}d_i\langle\mu,\alpha_i^\vee\rangle
\qquad
\Bigl(d=\sum_{i=1}^{r}d_i\alpha_i^\vee\Bigr).
$$
For a regular dominant weight $\mu$, denote by $V_\mu$ its irreducible representation and $v_\mu$ a highest-weight vector. Throughout, $\mathbb{P}(V)$ denotes the projective space of $1$-dimensional subspaces of $V$.

\begin{lemma}[Polarization and Schubert boundary]\label{lem:pol}
The weight $2\rho$ is regular dominant and lies in the root lattice. The representation $V_{2\rho}$ factors through $G_{\mathrm{ad}}=G/Z(G)$, and both the highest-weight embedding $\iota_{2\rho}: X\hookrightarrow\mathbb{P}(V_{2\rho})$ and its hyperplane bundle $L_{2\rho}$ are $G_{\mathrm{ad}}$-equivariant. Moreover,
\begin{equation}\label{eq:antican}
L_{2\rho}\simeq\det TX,
\qquad
\int_d c_1(TX)=\langle 2\rho,d\rangle=2\sum_{i=1}^{r}d_i.
\end{equation}
For any regular dominant weight $\mu$ and $w\in W$, let $p_w$ be a nonzero linear functional on the extremal weight line $(V_\mu)_{w\mu}$ extended by zero on all other weight spaces. Its section of $L_\mu$ satisfies
$$
X_w\cap\{p_w\ne0\}=BwB/B,
\qquad
\operatorname{Supp}\operatorname{div}(p_w|_{X_w})=\partial X_w.
$$
On a reduced-word Bott--Samelson resolution $r_w:Z_w\to X_w$, the pullback $r_w^*p_w$ vanishes to positive order along every boundary prime divisor and is nowhere zero off $\partial Z_w$.
\end{lemma}

\begin{proof}
Since $2\rho$ lies in the root lattice and $\langle2\rho,\alpha_i^\vee\rangle=2>0$ for every $i$, $V_{2\rho}$, $\iota_{2\rho}$, and $L_{2\rho}$ descend to $G_{\mathrm{ad}}$. With our choice of $B$, the determinant of $T_{eB}X=\mathfrak{g}/\mathfrak{b}$ has weight $-2\rho$, so $\det TX\simeq L_{2\rho}$, and summing degrees over the simple Schubert curves yields \eqref{eq:antican}.

By the Chevalley divisor formula for extremal sections \cite[\S 1]{BL01}, the coefficient of each codimension-$1$ Schubert boundary divisor $X_{ws_\beta}\subset X_w$ in $\operatorname{div}(p_w|_{X_w})$ is $\langle\mu,\beta^\vee\rangle>0$, and there are no other components. Since $r_w:Z_w\to X_w$ is an isomorphism over the open cell and every boundary divisor of $Z_w$ deletes a letter from the reduced word for $w$ (hence maps into $\partial X_w$), we obtain $\operatorname{Supp}\operatorname{div}(r_w^*p_w)=r_w^{-1}(\partial X_w)=\partial Z_w$.
\end{proof}

\subsection{The Graph-Space Hyperplane and Output Base Point}

Put $\lambda=2\rho$, $e=\langle\lambda,d\rangle$, and $V_{\mathrm{pol}}=V_\lambda\otimes H^0(\mathbb{P}^{1},\mathcal{O}(e))$. On a smooth source $C\simeq\mathbb{P}^{1}$, the three ordered markings determine the coordinate $(p_1,p_2,p_3)=(0,1,\infty)$, and composing $h$ with $\iota_\lambda$ gives a basepoint-free tuple of binary forms
$$
\iota_\lambda h([Z:W])=[F(Z,W)],
\qquad [F]\in\mathbb{P}(V_{\mathrm{pol}}),
\qquad F(z)\ne0\quad(\forall z\in\mathbb{P}^{1}).
$$
To extend the assignment $h\mapsto[F]$ to nodal sources, we use the
cross-ratio construction of Bertram and Kley
\cite[proof of Lemma~4.2]{BK05}.
Let $h_{\mathrm{univ}}:\mathcal{C}_M\to X$ be the universal map.
Under the identification
$\mathcal{C}_M\simeq\overline{\mathcal{M}}_{0,4}(X,d)$,
forgetting the map and stabilizing the four-pointed curve gives the morphism
$c:\mathcal{C}_M\to\overline{\mathcal{M}}_{0,4}\simeq\mathbb{P}^1$.
We choose the coordinate on $\mathbb{P}^1$ so that
$(c(p_1),c(p_2),c(p_3))=(0,1,\infty)$.

The pair $(\iota_\lambda\circ h_{\mathrm{univ}},c)$ defines a family
of maps of bidegree $(e,1)$ to
$\mathbb{P}(V_\lambda)\times\mathbb{P}^1$.
Forgetting the three markings and stabilizing these maps gives the
morphism $g$ in \eqref{eq:graph-map}. Composing $g$ with Givental's
graph-space contraction $\kappa$ \cite[proof of the Main Lemma]{Giv96}
yields the desired extension $\Phi=\kappa\circ g$.
\begin{equation}\label{eq:graph-map}
\begin{tikzcd}[column sep=large,row sep=large]
\mathcal{C}_M \arrow[r,"{(\iota_\lambda\circ h_{\mathrm{univ}},\,c)}"] \arrow[d,"{\text{universal curve}}"'] &
\mathbb{P}(V_\lambda)\times\mathbb{P}^{1} & \\
M \arrow[r,"{g}"] &
\overline{\mathcal{M}}_{0,0}\bigl(\mathbb{P}(V_\lambda)\times\mathbb{P}^{1},(e,1)\bigr)
\arrow[r,"{\kappa}"] &
\mathbb{P}(V_{\mathrm{pol}})
\end{tikzcd}
\end{equation}
Both $g$ and $\kappa$ are $T_{\mathrm{ad}}$-equivariant (with trivial $T_{\mathrm{ad}}$-action on $\mathbb{P}^{1}$).

Stabilization of the $3$-pointed source contracts every component except the median component $C_0$, which $c$ identifies with $\mathbb{P}^{1}$. Let $P_0$ be a basepoint-free tuple representing $\iota_\lambda h|_{C_0}$. For each tree attached to $C_0$ at $t\in\mathbb{P}^{1}$ of total degree $d_t$, let $\ell_t$ be a linear form vanishing at $t$. The contraction $\kappa$ multiplies $P_0$ by one common factor $\ell_t^{k_t}$ per attached tree:
\begin{equation}\label{eq:graph-formula}
[F]=\Bigl[P_0\prod_t\ell_t^{k_t}\Bigr],
\qquad k_t=\langle\lambda,d_t\rangle,
\qquad \deg P_0+\sum_t k_t=e.
\end{equation}
For $d=0$, the tuple is constant and $\Phi=\iota_\lambda$ on $M_{3,0}=X$.

\begin{lemma}[Output base point]\label{lem:basept}
For $h:(C,p_1,p_2,p_3)\to X$ and $[F]=\Phi(h)$,
$$
F(\infty)=0\iff h\in D.
$$
On the complement of $D$, $[F(\infty)]=\iota_\lambda(h(p_3))$.
\end{lemma}

\begin{proof}
A node separates $p_3$ from $p_1,p_2$ precisely when its edge lies on the path from $p_3$ to $C_0$. If $h\notin D$, then $p_3\in C_0$ and no tree attaches at the smooth marking $p_3$ (coordinate $\infty$), so \eqref{eq:graph-formula} gives $[F(\infty)]=[P_0(\infty)]=\iota_\lambda(h(p_3))$ and $F(\infty)\ne0$.

Conversely, if $h\in D$, then $p_3\notin C_0$, and its tree attaches at $\infty$ with positive total degree $d_\infty>0$ by the stability count in Section~2. By Lemma~\ref{lem:pol}, $k_\infty=\langle2\rho,d_\infty\rangle>0$, so the factor $\ell_\infty^{k_\infty}$ in \eqref{eq:graph-formula} forces $F(\infty)=0$.
\end{proof}

\paragraph{The relative hyperplane $H_w$ over $S$.}
Over the mixing base $S$, \eqref{eq:graph-map} induces the commutative diagram (with $\Phi_Y=\overline{\Phi}\circ\pi$ and $\mathcal{V}_J=E_J\times^{T_{\mathrm{ad}}}V_{\mathrm{pol}}$):
\begin{equation}\label{eq:mixed-graph}
\begin{tikzcd}[column sep=large,row sep=normal]
Y \arrow[r,"{\pi}"] \arrow[dr,"{q}"'] &
\overline{M} \arrow[r,"{\overline{\Phi}}"] \arrow[d,"{p}"] &
\mathbb{P}_{S}(\mathcal{V}_J) \arrow[dl,"{\pi_{\mathbb{P}}}"] \\
& S &
\end{tikzcd}
\end{equation}
Fixing a trivialization of $\mathcal{O}_{\mathbb{P}^{1}}(e)|_\infty$, evaluation at $\infty$ followed by $p_w$ is $T_{\mathrm{ad}}$-equivariant onto $\mathbb{C}_{w\lambda}$, since $p_w((tF)(\infty))=e^{w\lambda}(t)p_w(F(\infty))$. This defines a surjection $\mathcal{V}_J\twoheadrightarrow\mathcal{L}_{w\lambda}=E_J\times^{T_{\mathrm{ad}}}\mathbb{C}_{w\lambda}$. Restricting to the tautological line subbundle $\mathcal{O}_{\mathbb{P}_{S}(\mathcal{V}_J)}(-1)$ cuts out a relative hyperplane $H_w\subset\mathbb{P}_{S}(\mathcal{V}_J)$ with
\begin{equation}\label{eq:hyperplane}
\mathcal{O}(H_w)=\mathcal{O}_{\mathbb{P}_{S}(\mathcal{V}_J)}(1)\otimes\pi_{\mathbb{P}}^*\mathcal{L}_{w\lambda}.
\end{equation}

\begin{lemma}[Support of the graph hyperplane]\label{lem:Hw}
The inverse image of $H_w$ in $Y$ has reduced support
$$
(\Phi_Y^{-1}H_w)_{\mathrm{red}}=D_Y\cup\partial Z_{w,Y}.
$$
\end{lemma}

\begin{proof}
In a local trivialization of $E_J$, write $[F]$ for the graph tuple of $y\in Y$ and $z_w$ for its output resolution lift. By Lemma~\ref{lem:basept}, $F(\infty)=0$ on $D_Y$, so $p_w(F(\infty))=0$. Off $D_Y$, the line $[F(\infty)]$ equals $\iota_\lambda(r_w(z_w))$, so Lemma~\ref{lem:pol} gives
$$
p_w(F(\infty))\ne0\iff r_w(z_w)\in BwB/B\iff z_w\notin\partial Z_w.
$$
Since local equations in different trivializations differ by a unit, the zero locus is well-defined and has reduced support $D_Y\cup\partial Z_{w,Y}$.
\end{proof}

\begin{proposition}[A big and nef divisor supported on $\Delta$]\label{prop:bignef}
On every positive-dimensional irreducible component $Y_0$ of $Y$, the reduced boundary $\Delta\cap Y_0$ supports an effective big and nef Cartier divisor $A$ whose line bundle $\mathcal{O}_{Y_0}(A)$ is the pullback of a big and nef line bundle on the coarse component $Y_{0,c}$.
\end{proposition}

\begin{proof}
On $\mathbb{P}_{S}(\mathcal{V}_J)$, set $H=H_w+b\pi_{\mathbb{P}}^*B_J$ (taking $H=H_w$ if $S$ is a point). Its line bundle is
$$
\mathcal{O}(H)=\mathcal{O}_{\mathbb{P}_{S}(\mathcal{V}_J)}(1)
\otimes\pi_{\mathbb{P}}^*\bigl(\mathcal{L}_{w\lambda}\otimes\mathcal{O}_{S}(bB_J)\bigr).
$$
Since $\mathcal{O}(1)$ is $\pi_{\mathbb{P}}$-relatively ample and $\mathcal{O}_{S}(B_J)$ has degree $1$ on every positive-dimensional projective-space factor of $S$ (hence is ample on $S$), $H$ is effective and ample for $b\gg0$.

Fix an irreducible component $Y_0$ of $Y$ of dimension $m>0$. By Proposition~\ref{prop:Y-smooth}, the open locus $U\subset Y_0$ of smooth sources, open-cell lifts, and base points outside $B_J$ is dense. By Lemma~\ref{lem:Hw}, the defining section of $H$ is nowhere zero on $U$. Hence its pullback $A=(\Phi_Y|_{Y_0})^*H$ is an effective Cartier divisor on $Y_0$ with
$$
\operatorname{Supp} A=(D_Y\cup\partial Z_{w,Y}\cup B_{J,Y})\cap Y_0=\Delta\cap Y_0.
$$
For $y\in U$, write $\Phi_Y(y)=(s,[F])$ in a local trivialization, and let $r_u^\circ,r_v^\circ,r_w^\circ$ denote the open-cell isomorphisms. Then $(s,[F])$ uniquely reconstructs $h_F$ and its three lifts:
$$
\begin{gathered}
h_F(z)=\iota_\lambda^{-1}([F(z)]),\qquad (p_1,p_2,p_3)=(0,1,\infty),\\
z_u=(r_u^\circ)^{-1}\bigl(\gamma_1(s)^{-1}h_F(0)\bigr),\quad
z_v=(r_v^\circ)^{-1}\bigl(\gamma_2(s)^{-1}h_F(1)\bigr),\quad
z_w=(r_w^\circ)^{-1}\bigl(h_F(\infty)\bigr),
\end{gathered}
$$
with $\operatorname{Aut}(y)\subseteq\operatorname{Aut}(\mathbb{P}^{1};0,1,\infty)=\{1\}$. Thus $\Phi_Y(y)=\Phi_Y(y')\implies y\simeq y'$ on $U$, so $\Phi_Y|_U$ is quasi-finite. Setting $V_0=\Phi_Y(Y_0)_{\mathrm{red}}=\overline{\Phi_Y(U)}_{\mathrm{red}}$, we get $\dim V_0=\dim U=m$.

Let $p_0:Y_0\to Y_{0,c}$ be the coarse moduli morphism. Since $V_0$ is a variety, $\Phi_Y|_{Y_0}$ factors uniquely through $Y_{0,c}$:
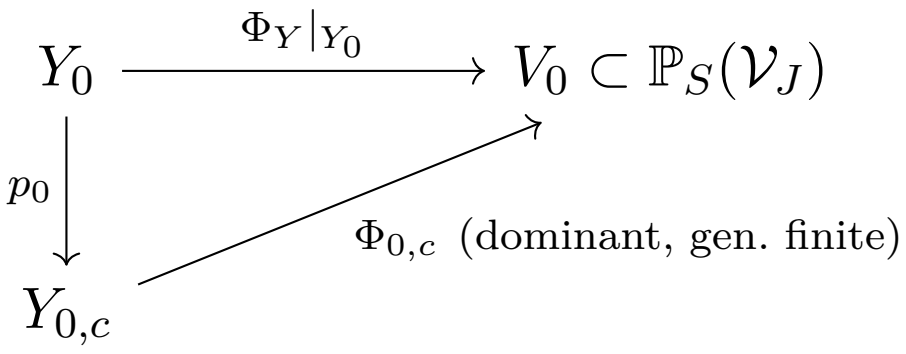
$$
\begin{tikzcd}[column sep=6em,row sep=2.5em]
Y_0 \arrow[r,"{\Phi_Y|_{Y_0}}"] \arrow[d,"{p_0}"'] &
V_0\subset\mathbb{P}_{S}(\mathcal{V}_J) \\
Y_{0,c} \arrow[ur,"{\Phi_{0,c}\ (\text{dominant, gen.\ finite})}"'] &
\end{tikzcd}
$$
Because $\dim Y_{0,c}=m=\dim V_0$, $\Phi_{0,c}$ is dominant and generically finite. Therefore $A_c=\Phi_{0,c}^*\mathcal{O}_{V_0}(H)$ is big and nef on $Y_{0,c}$, and $p_0^*A_c\simeq\mathcal{O}_{Y_0}(A)$. The pullback $p_0^*A_c$ is nef. Since $(p_0)_*\mathcal{O}_{Y_0}=\mathcal{O}_{Y_{0,c}}$, the projection formula gives,
$$
H^0(Y_0,p_0^*A_c^{\otimes k})
\simeq H^0(Y_{0,c},A_c^{\otimes k})
\qquad(k\geq 0).
$$
Since $A_c$ is big, its pullback is big as well.
\end{proof}

\subsection{Root Stacks and Vanishing for the Reduced Boundary}

The divisor $A$ from Proposition~\ref{prop:bignef} may carry multiplicities along components of $\Delta$, whereas \eqref{eq:Y-chi} involves the reduced ideal $\mathcal{O}_Y(-\Delta)$. For $n$ sufficiently large, we have$\left\lceil\frac{A}{n}\right\rceil=\Delta.$ This suggests passing to the $n$-th root stack along the $D_j$, where the pullback of $A/n$ becomes integral. The ideal of this integral divisor pushes forward to $\mathcal O_Y(-\Delta)$.

\begin{lemma}[Boundary vanishing]\label{lem:vanishing}
Let $p : \mathcal{Y} \to Y_c$ be the coarse moduli morphism of a smooth integral proper Deligne--Mumford stack over $\mathbb{C}$, with $Y_c$ an algebraic variety. Let $A$ be an effective Cartier divisor on $\mathcal{Y}$ whose reduced support $\Delta$ has simple normal crossings. If the rational line bundle $p_*^{\mathbb{Q}}\mathcal{O}_{\mathcal{Y}}(A) \in \operatorname{Pic}(Y_c) \otimes \mathbb{Q}$ is big and nef, then
$$
H^i\bigl(\mathcal{Y},\mathcal{O}_{\mathcal{Y}}(-\Delta)\bigr) = 0
\qquad (0 \le i < \dim\mathcal{Y}).
$$
\end{lemma}

\begin{proof}
Write $A = \sum_j a_j D_j$ ($a_j \in \mathbb{Z}_{>0}$) and $\Delta = \sum_j D_j$. Choose a positive integer $n$ such that $n > a_j$ for every $j$ (taking $n = 1$ if $\Delta = \emptyset$), so that $0 < a_j/n < 1$ for every $j$ and $\lceil A/n\rceil = \Delta$.

Let $\tau:\mathcal{R}\to\mathcal{Y}$ be the stack obtained by
taking the $n$-th roots of the pairs
$(\mathcal{O}_{\mathcal{Y}}(D_j),1_{D_j})$ simultaneously.
Since root stacks commute with base change, on an \'etale atlas
of $\mathcal{Y}$ this is the construction of
\cite[Theorem~4.1(i),(ii)]{MO05}.
Set $q=p\circ\tau$ and $E_j=(\tau^{-1}D_j)_{\mathrm{red}}$. Over an \'etale chart $u : U = \operatorname{Spec} R \to \mathcal{Y}$ with local boundary equations $t_1,\ldots,t_h$, we have the \'etale base-change square
\begin{equation}\label{eq:root-chart}
\begin{tikzcd}[column sep=5.5em,row sep=1.7em]
\mathcal{R}\times_{\mathcal{Y}} U = [\operatorname{Spec} B/\mu_n^h]
 \arrow[r,"{u_{\mathcal{R}}\ \text{(\'etale)}}"] \arrow[d,"{\tau_U}"']
 \arrow[dr,phantom,"\lrcorner",very near start]
 & \mathcal{R} \arrow[d,"{\tau}"] \\
U = \operatorname{Spec} R \arrow[r,"{u\ \text{(\'etale)}}"]
 & \mathcal{Y} \arrow[d,"{p}"] \\
 & Y_c
\end{tikzcd}
\end{equation}
where $B = R[z_1,\ldots,z_h]/(z_1^n-t_1,\ldots,z_h^n-t_h)$ and $\mu_n^h$ scales each $z_j$ independently. Because $\Delta$ has simple normal crossings, $\mathcal{R}$ is smooth; because $\tau$ is proper with relative coarse space $\mathcal{Y}$, $\mathcal{R}$ is proper with coarse moduli morphism $q = p \circ \tau$.

Put $L = \mathcal{O}_{\mathcal{R}}(\sum_j a_j E_j)$. From $z_j^n = t_j$ we have $\tau^*D_j = nE_j$, and hence
$$
L^{\otimes n} = \mathcal{O}_{\mathcal{R}}\Bigl(\sum_j a_j \tau^*D_j\Bigr)
 = \tau^*\mathcal{O}_{\mathcal{Y}}(A).
$$
We compute $R\tau_* L^\vee$ via \'etale base change in \eqref{eq:root-chart}. On $U$, $L^\vee$ corresponds to the ideal $z_1^{a_1}\cdots z_h^{a_h}B$. Because $\mu_n^h$-invariants are exact in characteristic zero, $R^k(\tau_U)_*(L^\vee|_{\mathcal{R}\times_{\mathcal{Y}} U}) = 0$ for $k > 0$. In degree $0$, a monomial $z_1^{m_1}\cdots z_h^{m_h}$ is $\mu_n^h$-invariant if and only if $n \mid m_j$ for all $j$; since $0 < a_j < n$, the smallest such exponent $\ge a_j$ is $m_j = n = n\lceil a_j/n\rceil$, giving \cite[Theorem 4.1(iii)]{MO05}
$$
(z_1^{a_1}\cdots z_h^{a_h}B)^{\mu_n^h}
 = t_1^{\lceil a_1/n\rceil}\cdots t_h^{\lceil a_h/n\rceil}R
 = t_1\cdots t_h R.
$$
These local ideals agree canonically on overlaps, so globally
\begin{equation}\label{eq:root-push}
R\tau_* L^\vee \simeq \mathcal{O}_{\mathcal{Y}}(-\lceil A/n\rceil)
 = \mathcal{O}_{\mathcal{Y}}(-\Delta).
\end{equation}

Choose $s > 0$ so that $\mathcal{O}_{\mathcal{Y}}(sA) \simeq p^*P$ for a line bundle $P$ on $Y_c$ \cite[Appendix A]{Hac08}. Then $L^{\otimes ns} \simeq \tau^*p^*P = q^*P$, so in $\operatorname{Pic}(Y_c) \otimes \mathbb{Q}$,
$$
q_*^{\mathbb{Q}} L = \frac{[P]}{ns} = \frac{1}{n}\,p_*^{\mathbb{Q}}\mathcal{O}_{\mathcal{Y}}(A)
$$
is big and nef. By \eqref{eq:root-push} and stacky Kawamata--Viehweg vanishing \cite[Theorem A.1]{Hac08},
$$
H^i\bigl(\mathcal{Y},\mathcal{O}_{\mathcal{Y}}(-\Delta)\bigr)
 \cong H^i(\mathcal{R},L^\vee) = 0
 \qquad (0 \le i < \dim\mathcal{R} = \dim\mathcal{Y}).
 \eqno\hbox{\qedhere}
$$
\end{proof}

\subsection{Proof of Theorem~\ref{thm:main}: Positivity and Finite Support}

\begin{proof}[Proof of Theorem~\ref{thm:main}]
Fix $u,v,w,d$ and a multi-index $J \in \mathbb{Z}_{\ge 0}^r$, and choose general translates $\gamma \in \Gamma$ as in Proposition~\ref{prop:Y-smooth}. Set
$$
a = \ell(u)+\ell(v)-\ell(w), \qquad
m = |J| + \int_d c_1(TX) - a, \qquad
\mathcal{I} = \mathcal{O}_Y(-\Delta).
$$
If $Y = \emptyset$ (in particular whenever $m < 0$), Proposition~\ref{prop:Y-chi} gives $[x^J]N_{uv}^{w,d} = 0$. Assume henceforth that $Y \ne \emptyset$, so $Y$ is smooth of pure dimension $m \ge 0$.

\textbf{Step 1: Projectivity of the coarse space $Y_c$ via tame base change.}
Let $M_c$ be the projective coarse moduli space of $M$. On a trivializing open $U \subset S$ of $E_J$, the coarse map $U \times M \to U \times M_c$ glues to a tame coarse moduli morphism $p_M : \overline{M} \to M_{J,c} = E_J \times^{T_{\mathrm{ad}}} M_c$. Since $\mathcal{W}$ is a scheme, $f$ factors as $f = f_c \circ p_M$. Define $Y_c = M_{J,c} \times_{\mathcal{W}} Z$ using $f_c$ and $r_\gamma$. Indeed,
$$
\begin{aligned}
\overline M\times_{M_{J,c}}Y_c
&\simeq \overline M\times_{M_{J,c}}
(M_{J,c}\times_{\mathcal W}Z)\\
&\simeq \overline M\times_{\mathcal W}Z=Y.
\end{aligned}
$$
Thus the left square below is Cartesian.
\begin{equation}\label{eq:coarse-incidence}
\begin{tikzcd}[column sep=large,row sep=1.7em]
Y \arrow[r,"{\pi}"] \arrow[d,"{p_Y}"'] \arrow[dr,phantom,"\lrcorner",very near start]
 & \overline{M} \arrow[r,"{f}"] \arrow[d,"{p_M}"] & \mathcal{W} \arrow[d,equal] \\
Y_c \arrow[r,"{\operatorname{pr}_1}"] & M_{J,c} \arrow[r,"{f_c}"] & \mathcal{W}
\end{tikzcd}
\end{equation}
with $p_Y(h,z) = (p_M(h),z)$. As the base change of the tame coarse map $p_M$ along $\operatorname{pr}_1$, $p_Y : Y \to Y_c$ is the coarse moduli morphism of $Y$ \cite[Corollary 3.3(a)]{AOV08}.

Since the relative diagonal of $\mathcal{W}/S$ is closed, $Y_c = (f_c,r_\gamma)^{-1}(\operatorname{diag}_{\mathcal{W}/S})$ is closed in $M_{J,c} \times_S Z$. Set $F_c = M_c \times Z^u \times Z^v \times Z_w$; each factor is normal and projective (normality of $M_c$ follows from local quotient charts). By \cite[Theorem 2.14]{Brion15}, $F_c$ admits a $T_{\mathrm{ad}}$-linearized very ample line bundle $\mathcal{A}_c$. Putting $V_c = H^0(F_c,\mathcal{A}_c)^*$, the $T_{\mathrm{ad}}$-equivariant embedding $F_c \hookrightarrow \mathbb{P}(V_c)$ yields closed immersions
$$
Y_c \lhook\joinrel\longrightarrow M_{J,c} \times_S Z \simeq E_J \times^{T_{\mathrm{ad}}} F_c
 \lhook\joinrel\longrightarrow \mathbb{P}_S\bigl(E_J \times^{T_{\mathrm{ad}}} V_c\bigr)
 \xrightarrow{\ \text{proj. bundle}\ } S.
$$
Hence $Y_c$ is projective, because $S$ is projective.

\textbf{Step 2: Cohomology vanishing away from degree $m$.}
Because $Y$ is smooth, its decomposition into irreducible components $Y = \coprod_\nu Y_\nu$ is a finite disjoint union of open and closed smooth integral substacks, and correspondingly $Y_c = \coprod_\nu Y_{\nu,c}$ where each $Y_{\nu,c}$ is an integral projective variety (as $(p_Y)_*\mathcal{O}_{Y_\nu} = \mathcal{O}_{Y_{\nu,c}}$). For $m > 0$, applying Proposition~\ref{prop:bignef} and Lemma~\ref{lem:vanishing} to each $\mathcal{Y} = Y_\nu$ gives
$$
H^i(Y,\mathcal{I}) = \bigoplus_\nu H^i\bigl(Y_\nu,\mathcal{O}_{Y_\nu}(-\Delta_\nu)\bigr) = 0
\qquad (0 \le i < m).
$$
In degrees above $m$, exactness of $(p_Y)_*$ for tame coarse moduli morphisms \cite[Theorem 3.2]{AOV08} and Grothendieck vanishing on the scheme $Y_c$ yield
$$
H^i(Y,\mathcal{I}) \cong H^i\bigl(Y_c,(p_Y)_*\mathcal{I}\bigr) = 0
 \qquad (i > \dim Y_c = m).
$$
Consequently, for every $m \ge 0$, $\chi(Y,\mathcal{I}) = (-1)^m\dim_{\mathbb{C}} H^m(Y,\mathcal{I})$.

\textbf{Step 3: Sign parity and nonnegativity of Taylor coefficients.}
By \eqref{eq:antican},
$$
a + |J| + m = 2|J| + \int_d c_1(TX) = 2|J| + 2\sum_{i=1}^r d_i \equiv 0 \pmod{2},
$$
so $(-1)^{|J|+m} = (-1)^a$. Substituting into Proposition~\ref{prop:Y-chi} proves
\begin{equation}\label{eq:top-cohomology}
[x^J]\bigl((-1)^a N_{uv}^{w,d}\bigr) =
 \dim_{\mathbb{C}} H^m\bigl(Y,\mathcal{O}_Y(-\Delta)\bigr) \in \mathbb{Z}_{\ge 0}.
\end{equation}
(When $m = 0$, the dense open locus of Proposition~\ref{prop:Y-smooth} is all of $Y$; every point has trivial stabilizer, so $Y$ is a finite reduced scheme, $\Delta = \emptyset$, and the right-hand side counts its points.)

\textbf{Step 4: Finite support via diagonal specialization.}
Put $P = (-1)^a N_{uv}^{w,d}$ and $c_J = [x^J]P$. We have established that
$$
P \in \mathbb{Z}\bigl[(1+x_1)^{\pm1},\ldots,(1+x_r)^{\pm1}\bigr],
\qquad c_J \in \mathbb{Z}_{\ge 0} \quad (\forall J \in \mathbb{Z}_{\ge 0}^r).
$$
Consider the diagonal specialization $F(t) = P(t,\ldots,t)$, whose Taylor series at $t = 0$ is
$$
F(t) = \sum_{k\ge 0} b_k t^k, \qquad b_k = \sum_{|J|=k} c_J \in \mathbb{Z}_{\ge 0}.
$$
The only possible finite pole of $F$ is at $t = -1$, so the power series converges on $|t| < 1$ and $F$ is regular at $t = 1$. By nonnegativity of $b_k$, for every $N \ge 0$,
$$
0 \le \sum_{k=0}^N b_k = \lim_{t\uparrow 1} \sum_{k=0}^N b_k t^k
 \le \lim_{t\uparrow 1} F(t) = F(1) < \infty.
$$
These nondecreasing integer partial sums are bounded above, hence stabilize: there exists $K$ such that
$$
k > K \implies 0 = b_k = \sum_{|J|=k} c_J \implies c_J = 0
\quad (\forall |J| = k).
$$
Since Taylor expansion at the origin is injective on $\mathbb{Z}[(1+x_1)^{\pm1},\ldots,(1+x_r)^{\pm1}]$, we conclude that $P = \sum_J c_J x^J \in \mathbb{Z}_{\ge 0}[x_1,\ldots,x_r]$.
\end{proof}

\bigskip
\noindent\textsc{Department of Mathematics, Michigan State University, East Lansing, MI 48824}\\
\textit{Email address:} \texttt{yanglika@msu.edu}

\end{document}